\documentclass[a4paper]{article}
\usepackage{graphicx}
\usepackage[margin=25mm]{geometry}
\usepackage{amsmath,amssymb,amsthm}
\usepackage{bm}
\usepackage{stmaryrd}
\usepackage{tikz}
\usetikzlibrary{decorations.markings}
\usetikzlibrary{calc}
\usepackage{tikz-cd}
\usepackage[colorlinks = true, linkcolor = blue, citecolor = blue]{hyperref}

\title{The Impact of Admissibility Conditions in Non-semisimple Skein Theory}
\author{Jennifer Brown and Benjamin Haïoun}
\date{\today}

\newtheorem{counter}{Counter}
\newtheorem{theorem}[counter]{Theorem}
\newtheorem*{theorem*}{Theorem}
\newtheorem{lemma}[counter]{Lemma}
\newtheorem{corollary}[counter]{Corollary}
\newtheorem{question}[counter]{Question}
\newtheorem{proposition}[counter]{Proposition}
\theoremstyle{definition}
\newtheorem{definition}[counter]{Definition}
\newtheorem{remark}[counter]{Remark}
\newtheorem{example}[counter]{Example}
\numberwithin{counter}{section}
\numberwithin{equation}{section}

\newcommand{\unit}{{\mathrm{1}\mkern-4mu{\mathchoice{}{}{\mskip-0.5mu}{\mskip-1mu}}\mathrm{l}}}

\renewcommand\AA{\mathcal{A}}
\renewcommand\SS{\mathcal{S}}

\newcommand\Cc{\mathbb{C}}
\newcommand\CC{\mathcal{C}}
\newcommand\DD{\mathcal{D}}
\newcommand\Dd{\mathbb{D}}

\newcommand\II{\mathcal{I}}

\newcommand\LL{\mathcal{L}}

\newcommand\inj{\hookrightarrow}
\DeclareMathOperator{\fib}{fib}
\DeclareMathOperator{\Res}{Res}
\DeclareMathOperator{\Vect}{Vect}
\DeclareMathOperator{\Sk}{Sk}

\DeclareMathOperator{\SkAlg}{SkAlg}
\DeclareMathOperator{\SkCat}{SkCat}

\DeclareMathOperator{\Dist}{Dist}

\DeclareMathOperator{\Surf}{\mathbb{S}urf}
\DeclareMathOperator{\Bimod}{Bimod}

\DeclareMathOperator{\End}{End}
\DeclareMathOperator{\Hom}{Hom}
\DeclareMathOperator{\id}{id}
\DeclareMathOperator{\Fun}{Fun}
\DeclareMathOperator{\Proj}{Proj}
\DeclareMathOperator{\comod}{comod}
\let\mod\relax
\DeclareMathOperator{\mod}{mod}
\tikzset{rightymissy/.style={path picture={\draw[black](path picture bounding box.south east) -- (path picture bounding box.south west) -- (path picture bounding box.north west) -- (path picture bounding box.north east);}}} 

\begin{document}

\maketitle
\begin{abstract}
We use the framework developed in \cite{BHskcat} to study the impact of admissibility conditions (i.e. restricting decorations to a tensor ideal in a non-semisimple ribbon category) on various skein theoretic constructions. 
More precisely, we introduce internal skein algebras associated to the admissible skein theory and compare them with the unrestricted internal skein algebras using a pair of adjoint functors built from inclusion and restriction. We exploit this first comparison to build maps between various notions of non-internal skein algebras in this non-semisimple setting.

In particular, we show that one can essentially disregard admissibility conditions when defining the internal skein algebra, and we illustrate this result with an isomorphism between the internal skein algebra and Lê's stated skein algebra for Luztig's divided power quantum group at a root of unity. 

On the other hand, we show that these admissibility conditions do matter for non-internal skein algebra, and show by explicit computations that the canonical comparison maps can in general have non-trivial kernel and cokernel. 
\end{abstract}
\tableofcontents

\section{Introduction}

We study internal skein algebras and modules, see Definitions \ref{def:internalskeinalg} and \ref{def:internalskeinmodule}, built from \emph{cp-ribbon} categories, i.e. balanced, braided cp-rigid \cite[Def-Prop. 1.3]{BJS} categories whose balancing is a ribbon structure on the subcategory of dualizable objects. 
Such categories are given by free cocompletions of tensor ideals in ribbon categories $\II \subset \AA$. The motivating and best-studied examples are ideals of projective objects $\Proj \AA \subset \AA$ in non-semisimple tensor categories. The prominent role of admissibility conditions in non-semisimple skein theory is a major motivation for restricting to such tensor ideals.

We show that restriction of presheaves gives a straightforward relationship between the $\II$ and $\AA$ internal skein algebras:
\begin{theorem*}[Theorem \ref{thm:compareIIandAAinternalskeins}]
    Let $\Sigma$ be a surface with a chosen arc in its boundary, and $\II\subseteq \AA$ a tensor ideal in a ribbon category. Let $\Sk^{int}_\II(\Sigma)\in\widehat\II = \Fun(\II^{op},\Vect)$ be the modified internal skein algebra of \cite{BHskcat} and $\Sk^{int}_\AA(\Sigma) \in \widehat\AA$ be the usual internal skein algebra. 
    Denote $Res: \widehat\AA\to \widehat\II$ the restriction of presheaves. 
    
    Then the canonical map
    $$\Sk^{int}_\II(\Sigma) \to Res(\Sk^{int}_\AA(\Sigma))$$
    is an isomorphism of algebras.
\end{theorem*}
In this result and in general we do not need to assume that $\AA$ is abelian, although this is true in many of our examples.
%, nor do we need any finiteness assumption besides cp-rigidity.
As in the authors' preceding joint article \cite{BHskcat}, working with free co-completions allows us to lift finiteness constraints besides cp-rigidity.
For instance, we can apply Theorem \ref{thm:compareIIandAAinternalskeins} to the case of tilting modules and generalize the main result of \cite{HaiounStated} beyond the semisimple case:
\begin{theorem*}[Theorem \ref{thm:statedinternalskein}]
     Suppose $\AA = Kar(TL) = Tilt$ is the category of tilting $\mathcal{U}_q^L(\mathfrak{sl}_2)$-modules at $q\in \mathbb C^\times$ any parameter, possibly a root of unity, and $\II$ is the ideal of projective tilting modules.

The stated skein algebra $\SS_\AA(\Sigma) \in \mathcal{O}_q(SL_2){-}\comod$ coincides with the modified internal skein algebra $\Sk^{int}_\II(\Sigma) \in \widehat\II \simeq \mathcal{O}_q(SL_2){-}\comod$.
\end{theorem*}

Admissibility conditions aside, the co-completion $\widehat\II$ is sometimes much better understood than $\widehat\AA$. 
Suppose $\AA=H{-}\mod^{fd}$ is the category of finite dimensional modules over a finite dimensional Hopf algebra $H$ and $\II = \Proj$ is the ideal of projective objects.
The free cocompletion $\widehat{\II}$ is the category of all (i.e. not-necessarily finite) modules, while $\AA$ doesn't admit a similarly concrete description in terms of modules over $H$. A similar story holds for categories of comodules, see Example \ref{ex:C-comod}.

% With the goal of better understanding the relationship between these categories, in Section \ref{sec:inclusion-res-free-cocomp} we study a adjoint pair of functors $\widehat{\iota} : \widehat{\II} \rightleftarrows \widehat{\AA}
% : \Res$ theory for general tensor ideals in ribbon categories.

We study the relationship between these categories in Section \ref{sec:inclusion-res-free-cocomp} via an adjoint pair of functors $\widehat{\iota} : \widehat{\II} \rightleftarrows \widehat{\AA}
: \Res$. We obtain in Section \ref{sec:comparing-skalg} a fully algebraic description of a triangle \eqref{eq:triangleComparisonSkeinalg} comparing three types of skein algebras associated to a punctured surface $\Sigma$:
\begin{equation*}
    \begin{tikzpicture}[xscale = 1.5, baseline = 10pt]
        \node (A) at (0,1) {$\SkAlg_\AA(\Sigma)$};
        \node (I) at (2,1) {$\SkAlg_\II(\Sigma)$};
        \node (Adm) at (1,0) {$\SkAlg_\II^{adm}(\Sigma)$};
        \draw[->] (A) -- (I) node[midway, above]{\small $\Res_*$};
        \draw[->] (Adm) -- (A) node[midway, below left]{\small $\iota_*$};
        \draw[->] (I) -- (Adm) node[midway, below right=-2pt]{\small $\Gamma_0^*$};
    \end{tikzpicture}
\end{equation*}
where the map $\Gamma_0^*$ depends on the choice of an admissible skein in the 3-ball, which form a 1-dimensional space in the motivating example of the ideal of projectives in a unimodular tensor category.

For $H = u_{\sqrt{-1}}\mathfrak{sl}_2$ the small quantum group at a fourth root of unity and $\Sigma = Ann$ the annulus, we explicitly compute the maps and algebras of \eqref{eq:triangleComparisonSkeinalg}. This serves as a running example, see Examples \ref{ex:uqiPart1}, \ref{ex:uqiPart2}, and \ref{ex:uqiPart3}. 
In particular, we observe:
\begin{theorem*}[Theorem \ref{thm:triangleforuisl2atAnn}]
    All three maps in the triangle \eqref{eq:triangleComparisonSkeinalg} may have kernel and cokernel, even for $\II$ the ideal of projectives in a unimodular finite tensor category.
\end{theorem*}

\subsection{Future directions: Azumaya loci}

When $\AA$ is an appropriate family of representations of Lusztig's divided power quantum group at roots of unity, see Section \ref{sec:statedskein}, the cp-ribbon category of interest $\widehat{\II}$ has a very large Müger center. This is shown using the quantum Frobenius map \cite{LusztigQGrprootof1, NegronQuantumFrobeniusModularity}.
It is in fact invertible over its Müger center, see \cite{KinnearNonssCYcharacterstack} for the precise notion. Some shadows of this phenomenon have been observed explicitly for $SL_2$ in the celebrated work of \cite{BonahonWongRepKBSAIIIUnicityConj}, where it is conjectured that the Kauffman bracket skein algebra of a surface at a root of unity is Azumaya over its center on an open-dense locus. This conjecture was proven in  \cite{FrohmanKBLeUnicityKBSA} and with independent techniques in \cite{GanevJordanSafronovqFrobQuiverUnicityConj}.

While the conjecture is stated for the $\AA$-skein algebra, the stronger invertibility result of \cite{KinnearNonssCYcharacterstack} is for the $\II$-skein algebra.
Similarly, in \cite{GanevJordanSafronovqFrobQuiverUnicityConj} such Azumaya properties are shown for the $\II$-skein algebra for a very large class of reductive groups $G$ and roots of unity, then only extended to the $\AA$-skein algebra for $SL_2$. This raises the question of whether one can leverage the Azumaya properties of the $\II$-skein algebra to prove Azumaya properties of the $\AA$-skein algebra without appealing to group-specific arguments. 

A key object in this discussion is the reduced skein algebra at a point $p\in \operatorname{Ch}_G(\Sigma)$, defined as:
\begin{equation}
    \SkAlg_\AA(\Sigma,p) := \SkAlg_\AA(\Sigma)\underset{\mathcal{O}(\operatorname{Ch}_G(\Sigma))}{\otimes} \mathbb C,
\end{equation}
where the map $\mathcal{O}(\operatorname{Ch}_G(\Sigma))\to \mathbb C$ is evaluation at $p$. This construction applies just as well to the $\II$-skein algebra, giving $\SkAlg_\II(\Sigma,p)$.

A first step towards leveraging the $\II$-results to study the Azumaya locus for $\AA$-skein algebras could be to address the question:
\begin{question}
    For which points $p$ is the map
    \begin{equation}
        \SkAlg_\II(\Sigma,p) \to \SkAlg_\AA(\Sigma,p)
    \end{equation}
    induced by the canonical map $\SkAlg_\II(\Sigma) \to \SkAlg_\AA(\Sigma)$ an isomorphism?
    Do they form an open-dense set?
\end{question}

\subsection{Outline}
Section \ref{sec:background} starts with some categorical background then gives the definition of internal skein algebras for tensor ideals and recalls some of their basic properties. These notions will be central in the rest of the paper. This algebra is already defined using factorization homology in \cite{BBJ}, and the main novelty here is to give it a skein-theoretic description, which relies on \cite{BHskcat}.

Section \ref{sec:comparing} is the core of the paper, and compares skein constructions obtained from the ribbon category $\AA$ to those obtained from the tensor ideal $\II$. It begins with a comparison of the presentable categories themselves, and then goes on to compare internal skein algebras of surfaces, internal skein modules of 3-manifolds and skein algebras of surfaces. This last comparison turns out to be the most involved, and is treated with the small concrete example of $u_{\sqrt{-1}}\mathfrak{sl}_2$.

The paper concludes with Section \ref{sec:statedskein}, which focuses on representations of Lusztig's divided power quantum group at roots of unity and compares internal skein algebras in this context with the more explicit definition of stated skein algebras.

\subsection{Acknowledgments}
We are grateful to Francesco Costantino, Matthieu Faitg, David Jordan, Patrick Kinnear, and Jackson van Dyke for useful discussions on stated skein algebras in non-semisimple contexts, Azumaya loci of skein algebras and representations of Lusztig's divided power quantum group. 

The work of JB was funded by NSF grant DMS-2202753, by the ERC under the EU’s Horizon
2020 programme grant agreement No 948885.

Both authors gratefully acknowledge financial support by the Deutsche Forschungsgemeinschaft (DFG, German Research Foundation) under Germany’s Excellence Strategy – EXC 2121 “Quantum Universe” – 390833306, and as part of SFB 1624 – “Higher structures, moduli spaces and
integrability” – 506632645.

Both authors attest that no AI agents contributed to the mathematical content or the authorship of this article.

\section{Background}\label{sec:background}
In the interest of a self-contained treatment we recount some key definitions and results from categorical algebra and skein theory.

\subsection{Free cocompletions}
We will assume our non-cocompleted categories to be small (i.e. their objects form a set) and linear over some unspecified field. 

\begin{definition}[\it Free cocompletion, cocontinuous extension]
    Let $\CC$ be a small linear category. The \emph{free cocompletion of $\CC$} is a cocomplete category $\widehat{C}$ with a full embedding $i:\CC\to \widehat{C}$ universal as a  functor to a cocomplete category.
    That is, every functor $F : \CC\to \DD$ into a cocomplete category $\DD$ has an essentially unique \emph{cocontinuous extension} $$\widetilde{F} : \widehat{\CC} \to \DD \ .$$ 
    % which preserves colimits and is unique up to unique natural transformation.
   \end{definition}
Note that the free cocompletion of a small linear category is linear but not necessarily small.  The free cocompletion is unique up to categorical equivalence and provides a symmetric monoidal 2-functor from the 2-category of small linear categories to the 2-category of presentable linear categories, $\widehat{(-)}: \operatorname{Cat}\to \Pr \ .$
We will call a functor $\CC^{op}\to\Vect$ a \emph{presheaf}. Presheaves are a useful model for free cocompletions:
\begin{lemma}[Presheaves as cocompletion]\label{lem:presheaves-as-cocomp}
  Let $\CC$ be a small linear category. The \emph{\bf Yoneda embedding}
  \begin{equation}
    \begin{aligned}
      y: \CC &\to \Fun(\CC^{op},\Vect) \\
      X &\mapsto \Hom(-,X) 
      % \\       c\overset{\varphi}{\to}d &\mapsto -\circ \varphi
    \end{aligned}
  \end{equation}
  exhibits $\Fun(\CC^{op},\Vect)$ as a free cocompletion of $\CC$. 
\end{lemma}
\begin{proof}
The presheaf category $\Fun(\CC^{op},\Vect)$ is cocontinuous with colimits computed pointwise. Any presheaf can be rewritten as a coend\footnote{See \cite{Loregian_2021} for an in depth treatment of coends.} of representable presheaves.   
\begin{equation}
    [X\mapsto F(X)] \simeq \int^{X\in \CC} \Hom(-,X)\otimes F(X).
\end{equation}
%where $X$ stands for the representable presheaf $\Hom(-,X)$ where appropriate.

The cocontinuous extension of a functor $F : \CC \to \DD$ to a cocomplete category $\DD$ is the functor $\widetilde{F}: \Fun(\CC^{op},\Vect) \to \DD$ given on a presheaf $g : \CC^{op}\to \Vect$ by the coend
    \begin{equation}\label{eq:extension-to-presheaves}
      \widetilde{F}(g) := \int^{X \in \CC} g(X) \otimes F(X) .
    \end{equation}

    The functor $\widetilde F$ above is cocontinuous with right adjoint
    \begin{equation}
        \begin{aligned}
      F^R: \DD &\to \Fun(\CC^{op},\Vect) \\
      Y &\mapsto \Hom_\DD(F(-),Y)
    \end{aligned}
    \end{equation}
    see e.g. \cite[Sec. 2.1]{DuggerSheavesHomotopy}.
By the co-Yoneda Lemma, $\widetilde{F}$ also restricts to $F$ on representable presheaves:
    \begin{equation}
      \int^{X\in \CC} \Hom(X,Y) \otimes F(X) \simeq F(Y).
    \end{equation}
    This can be proven directly from the definition of a coend using the fact that every morphism $X\to Y$ can be related to $\id_Y$. 
\end{proof}

    Given Lemma \ref{lem:presheaves-as-cocomp}, we will often write $\widehat{\CC}$ to mean $\Fun(\CC^{op},\Vect)$.
    Although presheaves are a reliable model for the free cocompletion, they're not always the most convenient one, as we'll see in the following example.
    \begin{example} \label{ex:C-comod}
    Any small locally-finite abelian category with enough projectives is of the form $C{-}\comod^{fd}$ for some co-algebra $C$ \cite{Takeuchi}.
    Let $\Proj \hookrightarrow C{-}\comod^{fd}$ be the full subcategory of finite-dimensional projective $C$-comodules and $C{-}\comod$ be the category of \emph{all} $C$-comodules. The free cocompletion of $\Proj$ is $C{-}\comod$.

    The equivalence of categories
    $$C{-}\comod \simeq \Fun(\Proj^{op},\Vect)$$
    is given on objects by 
    $$V \mapsto \left[ P \mapsto \Hom_{C{-}\comod}(P,V)\right]$$
    with inverse 
    $$F \mapsto \int^{P\in\Proj} P \otimes F(P)$$
    where the coend, taken in $C{-}\comod$, can be computed by first taking the colimit in the category of vector spaces and then afterwards equipping it with the $C$-comodule structure induced by that of each $P\otimes F(P)$.
    \end{example}

    \begin{example}\label{ex:uqiPart1}
    We illustrate our constructions with the following running example, see also Examples \ref{ex:uqiPart2} and \ref{ex:uqiPart3}.
        Let $H:= u_{\sqrt{-1}}(\mathfrak{sl}_2)$ be the ribbon Hopf algebra with generators and relations
        \begin{equation*}
            \big\langle E,F,K \ \big\vert\  E^2=0,\ F^2=0,\ K^2=1,\ EK=-KE,\ FK=-KF,\ EF=FE \big\rangle
        \end{equation*}
        and with Hopf algebra and ribbon structure as in \cite[Def. 7.2]{CGHP} for $r=2$ and $m=n=1$. The category $\II$ of finite-dimensional projective modules is generated by the regular module $H$ and direct sums and direct summands. It is a tensor ideal in the ribbon category $\AA\subseteq H{-}\operatorname{mod}$ generated by $H$ and the unit $\unit$.

        Free cocompletions are unaffected by taking direct sums and summands, so for computing $\widehat \II$ and $\widehat \AA$ we may treat $\II$ as having a single object $H$, and $\AA$ as having two objects, $\unit$ and $H$.
        The hom-spaces are as follows. First, there is a canonical isomorphism
        \begin{equation}\label{eq:EndH-iso-H}
            \begin{aligned}
                \mathrm{End}_H(H) &\simeq H^{op} & (-)\cdot h &\mapsto h.
            \end{aligned}
        \end{equation}
        In light of \eqref{eq:EndH-iso-H}, we will identify endomorphisms of $H$ with their associated elements of $H$. Next, $\Hom_H(H,\unit)$ is spanned by $\pi: H \to \unit$, given by the counit $\varepsilon$ on the level of vector space, and $\Hom_H(\unit,H)$ is spanned by $i:\unit\to H$ which maps 1 to the bottom vector $b=EF(1+K).$ 
        The compositions are $\pi\circ i =0$ and $i\circ \pi = \varepsilon(-)b = (-)\cdot b$.
        Note that there is a scalar choice for this bottom vector, and the choice we've made here determines all later scalar choices in this series of examples.

        We obtain very explicit descriptions of the free cocompletions. A functor $\II^{op} \to \Vect$ is determined by where it sends the generating object $H$, so we have
        \begin{equation}
            \widehat \II \simeq \Fun (BH^{op},\Vect) =\left\{ 
            \begin{tikzpicture}[baseline = -3pt]
            \node (W) at (1,0) {$V$};
            \draw[->] (W) to[out = -30, in = 30, looseness=3] node[pos = 0.8, right]{$h\in H$} (W);
            \end{tikzpicture}\right\} = H{-}\operatorname{mod},
        \end{equation}
        where $BH$ denotes the delooping of $H$. Similarly, 
        \begin{equation}
            \widehat \AA \simeq \left\{ 
            \begin{tikzpicture}[baseline = -3pt]
            \node (U) at (0,0) {$U$};
            \node (W) at (1,0) {$W$};
            \draw[->] (U) to[out = 50, in = 130, ->] node[pos = 0.5, above]{$\pi^*$} (W);
            \draw[->] (W) to[out = -130, in = -50, ->] node[pos = 0.5, below]{$i^*$} (U);
            \draw[->] (W) to[out = -30, in = 30, looseness=3] node[pos = 0.8, right]{$h\in H$} (W);
            \end{tikzpicture}
            \quad \Bigg\vert\quad i^* \circ \pi^* = 0, \pi^* \circ i^* = b \right\},
        \end{equation}
        where $U$ runs over all vector spaces and $W$ over representations of $H$.

The Yoneda embedding $y_\II: \II\to \widehat{\II}$ maps $H$ to the regular module $H$. On $\AA$ it is given by
\begin{equation*}
    y_\AA(H)  = \begin{tikzpicture}[baseline = -3pt]
            \node (U) at (0,0) {\small $\Hom(\Cc,H)$};
            \node (W) at (2,0) {\small $\Hom(H,H)$};
            \draw[->] (U) to[out = 50, in = 130, ->] node[pos = 0.5, above]{$\pi^*$} (W);
            \draw[->] (W) to[out = -130, in = -50, ->] node[pos = 0.5, below]{$i^*$} (U);
            \draw[->] (W) to[out = -30, in = 30, looseness=3] node[pos = 0.8, right]{$h\in H$} (W);
            \end{tikzpicture} 
            \simeq
            \begin{tikzpicture}[baseline = -3pt]
            \node (U) at (0,0) {$\Cc$};
            \node (W) at (1,0) {$H$};
            \draw[->] (U) to[out = 50, in = 130, ->] node[pos = 0.5, above]{$b$} (W);
            \draw[->] (W) to[out = -130, in = -50, ->] node[pos = 0.5, below]{$\varepsilon$} (U);
            \draw[->] (W) to[out = -30, in = 30, looseness=3] node[pos = 0.8, right]{$h\cdot (-)$} (W);
            \end{tikzpicture}
            \quad\quad\quad
    y_\AA(\unit)  = \begin{tikzpicture}[baseline = -3pt]
            \node (U) at (0,0) { $\Cc$};
            \node (W) at (1,0) { $\Cc$};
            \draw[->] (U) to[out = 50, in = 130, ->] node[pos = 0.5, above]{$1$} (W);
            \draw[->] (W) to[out = -130, in = -50, ->] node[pos = 0.5, below]{$0$} (U);
            \draw[->] (W) to[out = -30, in = 30, looseness=3] node[pos = 0.8, right]{$\varepsilon(h)$} (W);
            \end{tikzpicture} 
\end{equation*}
\begin{equation*}
\begin{tikzpicture}[baseline = 10pt]
            \node (T) at (0,1) { $y_\AA(H)$};
            \node (B) at (0,0) { $y_\AA(\Cc)$};
            \draw[->] (T) -- node[pos = 0.5, left]{$y_\AA(\pi)$} (B);
            \end{tikzpicture}
 \ =\ 
    \begin{tikzpicture}[baseline = 10pt]
            \node (T) at (0,1) { $\Cc\rightleftarrows H$};
            \node (B) at (0,0) { $\Cc\rightleftarrows \Cc$};
            \draw[->] (T) to[out = -45, in = 45, looseness = 0.8] node[pos = 0.5, right]{$\varepsilon$} (B);
            \draw[->] (T) to[out = -135, in = 135, looseness = 0.8] node[pos = 0.5, left]{$0$} (B);
            \end{tikzpicture} 
            \quad \text{ and }\quad
           \begin{tikzpicture}[baseline = 10pt]
            \node (T) at (0,1) { $y_\AA(\Cc)$};
            \node (B) at (0,0) { $y_\AA(H)$};
            \draw[->] (T) -- node[pos = 0.5, left]{$y_\AA(i)$} (B);
            \end{tikzpicture} 
            \ =\ 
        \begin{tikzpicture}[baseline = 10pt]
            \node (T) at (0,1) { $\Cc\rightleftarrows \Cc$};
            \node (B) at (0,0) { $\Cc\rightleftarrows H$};
            \draw[->] (T) to[out = -45, in = 45, looseness = 0.8] node[pos = 0.5, right]{$b$} (B);
            \draw[->] (T) to[out = -135, in = 135, looseness = 0.8] node[pos = 0.5, left]{$1$} (B);
            \end{tikzpicture} 
\end{equation*}
We remark however that $\widehat\AA$ also contains notable objects \emph{not} contained in the image of the Yoneda embedding, including a sheaf $\widehat{\iota}(\unit_\II)$ which will play an important role in Section \ref{sec:inclusion-res-free-cocomp}.
        
We've chosen to work with the smallest option containing $\II$ and the unit, but a more obvious choice could have been $H{-}\operatorname{mod}^{fd}$. Unfortunately, this category is not generated under direct sums and direct summands by a finite list of objects. Indeed it contains arbitrarily long indecomposable modules of the form
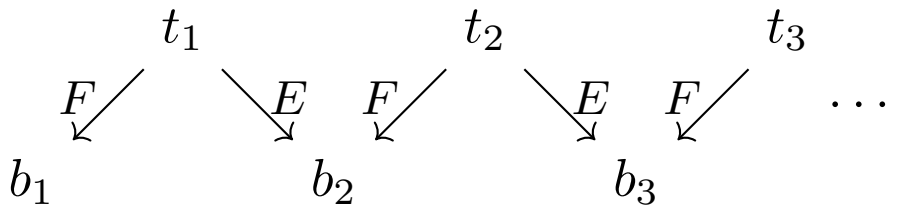
\begin{equation}
    \begin{tikzpicture}
    \node (T1) at (1,1) {$t_1$};
    \node (T2) at (3,1) {$t_2$};
    \node (T3) at (5,1) {$t_3$};
    \node (B1) at (0,0) {$b_1$};
    \node (B2) at (2,0) {$b_2$};
    \node (B3) at (4,0) {$b_3$};
    \draw[->] (T1) -- (B1) node[pos = 0.4, left]{\small $F$};
    \draw[->] (T2) -- (B2) node[pos = 0.4, left]{\small $F$};
    \draw[->] (T3) -- (B3) node[pos = 0.4, left]{\small $F$};
    \draw[->] (T1) -- (B2) node[pos = 0.4, right]{\small $E$};
    \draw[->] (T2) -- (B3) node[pos = 0.4, right]{\small $E$};
    \node at (5.5,0.5) {$\cdots$};
    \end{tikzpicture}
\end{equation}
which can make it cumbersome to work with.
    This example may convince the reader that $\widehat \II$ is often better-behaved than $\widehat \AA$. 
    \end{example}
  
\subsection{Internal skein theory}
Let $\AA$ be a ribbon category and $\II\subseteq\AA$ a tensor ideal. The presheaf category 
\begin{equation}
  \widehat \II := \Fun(\II^{op}, \Vect)
\end{equation}
is balanced, braided, monoidal, and presentable, see \cite{BHskcat}.
It is cp-rigid in the sense of \cite{BJS}.

Factorization homology over surfaces with coefficients in categories like $\widehat\II$ was studied by means of monadic reconstruction in \cite{BBJ}. In particular, they construct an internal endomorphism algebra $A_\Sigma \in \widehat\II$ for every punctured surface $\Sigma$ which encodes the factorization homology over $\Sigma$ via 
\begin{equation}
    \int_\Sigma\widehat\II \simeq A_\Sigma{-}\mod_{\widehat\II}\ .
\end{equation}
Moreover, the algebra $A_\Sigma$ can be computed explicitly from a handle decomposition of the surface as 
\begin{equation}
    A_{\Sigma_{g,n}} \simeq \LL^{\otimes 2g+n} \ , \quad \LL = \int^{X\in\II} X^*\otimes X
 \end{equation}
with algebra structure described in \cite[Def. 5.11]{BBJ}.

In the case $\II=\AA$, the results of \cite{CookeExcision} give a skein-theoretic description of factorization homology, which in turns allows for a skein-theoretic description of $A_\Sigma$, see \cite{GJS}.
We propose to give a skein-theoretic description of $A_\Sigma$ in the case $\II\neq \AA$ using the results of the two authors in \cite{BHskcat}.

% \subsubsection{Internal skein algebras and modules}
Let us recall the following definition from \cite{BBJ}. We use a left action of the disk on surfaces, the internal skein constructions in the case of a right action are equivalent \cite[Prop. 4.6]{HaiounStated}.
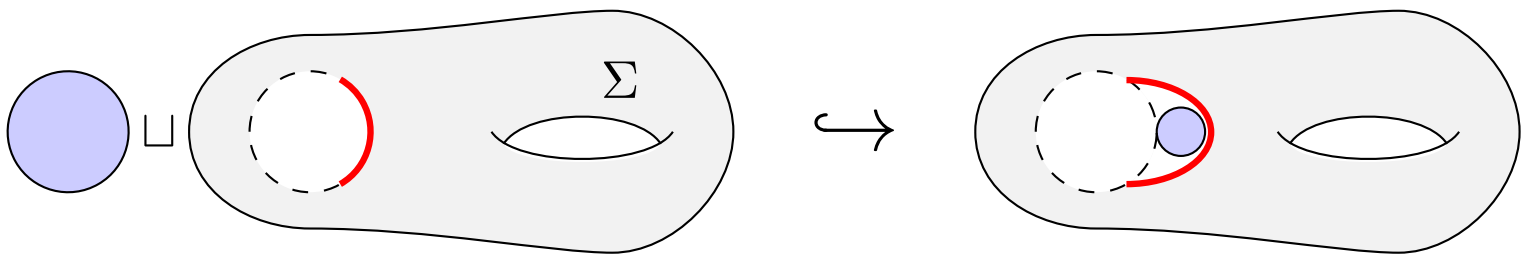
\begin{figure}[h]
    \centering
\begin{tikzpicture}[yscale = 0.8, xscale = -0.8]
\fill[gray!10] (4.5,1) .. controls (4.5,0.5) and (4,0.2) .. (3.5,0.2)	.. controls (2.5,0.2) and (1.5,0 ) .. (1,0)	.. controls (0.5,0 ) and (0,0.5 ) .. (0,1)	.. controls (0,1.5 ) and (0.5,2 ) .. (1,2)	.. controls (1.5,2 ) and (2.5,1.8) .. (3.5,1.8) .. controls (4,1.8) and (4.5,1.5) .. (4.5,1) -- cycle ;
\fill[white] (0.6,0.9) .. controls (0.7,0.7) and (1.8,0.7) .. (1.9,0.9) .. controls (1.7,1.2) and (0.8,1.2) .. (0.6,0.9);
\fill[white] (3.5,1) circle(0.5);
\draw[dashed] (3.5,1) circle(0.5);
\draw[very thick, red] (240:0.5)++(3.5,1) arc(240:120:0.5);
\draw (0.5,1) .. controls (0.7,0.7) and (1.8,0.7) .. (2,1);
\draw (0.6,0.9) .. controls (0.8,1.2) and (1.7,1.2) .. (1.9,0.9) node[midway, above right]{$\Sigma$};
\draw (4.5,1) .. controls (4.5,0.5) and (4,0.2) .. (3.5,0.2)	.. controls (2.5,0.2) and (1.5,0 ) .. (1,0)	.. controls (0.5,0 ) and (0,0.5 ) .. (0,1)	.. controls (0,1.5 ) and (0.5,2 ) .. (1,2)	.. controls (1.5,2 ) and (2.5,1.8) .. (3.5,1.8) .. controls (4,1.8) and (4.5,1.5) .. (4.5,1);
\node (sq) at (4.75,1){$\sqcup$}; 
\node[scale = 1.5] (incl) at (-1,1){$\inj$}; 
\fill[blue!20](240:0.5)++(5.5,1) arc(240:600:0.5);
\draw (240:0.5)++(5.5,1) arc(240:600:0.5);
\begin{scope}[xshift = -6.5cm]
\fill[gray!10] (4.5,1) .. controls (4.5,0.5) and (4,0.2) .. (3.5,0.2)	.. controls (2.5,0.2) and (1.5,0 ) .. (1,0)	.. controls (0.5,0 ) and (0,0.5 ) .. (0,1)	.. controls (0,1.5 ) and (0.5,2 ) .. (1,2)	.. controls (1.5,2 ) and (2.5,1.8) .. (3.5,1.8) .. controls (4,1.8) and (4.5,1.5) .. (4.5,1) -- cycle ;
\fill[white] (0.6,0.9) .. controls (0.7,0.7) and (1.8,0.7) .. (1.9,0.9) .. controls (1.7,1.2) and (0.8,1.2) .. (0.6,0.9);
\fill[white] (3.5,1) circle(0.5);
\fill[white] (240:0.5)++(3.5,1) arc(240:120:0.5) arc(90:270:0.7 and 0.43);
\fill[blue!20] (2.8, 1) circle (0.2);
\draw (2.8, 1) circle (0.2);
\draw[dashed] (3.5,1) circle(0.5);
\draw[very thick, red] (240:0.5)++(3.5,1) arc(270:90:0.7 and 0.43);
\draw (0.5,1) .. controls (0.7,0.7) and (1.8,0.7) .. (2,1);
\draw (0.6,0.9) .. controls (0.8,1.2) and (1.7,1.2) .. (1.9,0.9) node[midway, above right]{};
\draw (4.5,1) .. controls (4.5,0.5) and (4,0.2) .. (3.5,0.2)	.. controls (2.5,0.2) and (1.5,0 ) .. (1,0)	.. controls (0.5,0 ) and (0,0.5 ) .. (0,1)	.. controls (0,1.5 ) and (0.5,2 ) .. (1,2)	.. controls (1.5,2 ) and (2.5,1.8) .. (3.5,1.8) .. controls (4,1.8) and (4.5,1.5) .. (4.5,1);
\end{scope}
\end{tikzpicture}
\caption{The action of the disk on a surface with boundary}\label{fig:diskaction}
\end{figure}
\begin{definition}[\it gates, distinguished presheaf, $\II$-internal skein algebra] \label{def:internalskeinalg}
    Let $\Sigma$ be a connected oriented compact surface with non-empty boundary.
    Inserting a disk along a fixed interval in the boundary induces a module structure $\Dd \sqcup \Sigma \hookrightarrow \Sigma$ in the bicategory $\Surf$ as in Figure \ref{fig:diskaction}. We call this chosen interval a \emph{gate} and depict it by a thickened red section of the boundary in figures.
    Applying factorization homology, we obtain an action
\begin{equation}
    -\rhd- : \widehat\II \boxtimes \int_\Sigma\widehat\II \to  \int_\Sigma\widehat\II 
\end{equation}    of $\int_\Dd \widehat\II \simeq \widehat\II$ on $\int_\Sigma\widehat\II$ in $\Bimod$.

    The \emph{distinguished presheaf} $\Dist_\Sigma \in \int_\Sigma\widehat\II$ is the image of the unit under the functor $\Vect \to \int_\Sigma\widehat\II$ induced by the embedding $\emptyset \inj \Sigma$.
    The \textit{$\II$-internal skein algebra of $\Sigma$} is the internal endomorphism algebra \cite[Def 7.9.2]{EGNO} of $\Dist_\Sigma$ in $\widehat\II$:
    $$\Sk_\II^{int}(\Sigma) = \underline{\End}(\Dist_\Sigma)\in \widehat\II$$
In other words, it is the presheaf
    \begin{equation}\label{eq:int-alg-presheaf}
    \Sk_\II^{int}(\Sigma)(X) = \Hom_{\int_\Sigma\widehat\II}(X\rhd \Dist_\Sigma, \Dist_\Sigma)
    \end{equation}
\end{definition}
Both $\int_\Sigma\widehat\II$ and $\Dist_\Sigma$ were described in skein-theoretic terms in \cite{BHskcat}, using coends.
This description extends to internal skein algebras:

    \begin{theorem}\label{thm:internal-alg-coend}
    The $\II$-internal skein algebra of $\Sigma$ can be described explicitly as the coend 
    \begin{equation}\label{eq:coend-for-int-alg}
        \Sk_\II^{int}(\Sigma) = \int^{X\in\II} X \otimes \Sk_\II(\Sigma\times[0,1];X,\emptyset)
    \end{equation}
    where the last term is the admissible skein module of $\Sigma\times[0,1]$. 
    We've variously identified $X \in\II$ with its image under free cocompletion $\II \hookrightarrow \widehat{\II}$ and with the labelling on $\Sigma\times \{0\}$ induced by the inclusion of the disk in $\Sigma$ near the gate, as appropriate.
    Its algebra structure is given by stacking skeins as in Figure \ref{fig:algStrSkInt}.
\end{theorem}
\begin{figure}
    \centering
\begin{tikzpicture}[yscale = 1.5, xscale = 1.5, baseline = 15pt]
        \fill[gray, opacity = 0.2] (0,0) -- (-0.5,1) -- (2,1) -- (2.5,0) -- cycle;
        \draw[red] (0,0)--++(-0.5,1);
        \draw (-0.1,0.55) node{\small $\bullet$} to[out = 80, in = 160, looseness = 1.4] node[midway, rotate = 0]{\tiny $\blacktriangleright$}node[midway,above]{\footnotesize $X$}(1.3,0.9);
        \node[rectangle, fill=white,  inner sep = 5pt, anchor = west] at (1.3,0.9) {$\hspace{0.5cm}\Gamma \hspace{1cm}$};
        \node[rightymissy,  inner sep = 5pt, anchor = west] at (1.3,0.9) {$\hspace{0.5cm}\Gamma \hspace{0.5cm}$};
        \node at (2,1.5){$\Sigma$};
        \fill[gray, opacity = 0.2] (0,0.8) -- (-0.5,1.8) -- (2,1.8) -- (2.5,0.8) -- cycle;
        \fill[gray, opacity = 0.1] (0,0) -- (-0.5,1) --(-0.5,1.8) -- (2,1.8) --(2.5,0.8) -- (2.5,0) -- cycle;
        \fill[gray, opacity = 0.1] (0,0) rectangle (2.5,0.8);
\end{tikzpicture}
$\cdot$
\begin{tikzpicture}[yscale = 1.5, xscale = 1.5, baseline = 15pt]
        \fill[gray, opacity = 0.2] (0,0) -- (-0.5,1) -- (2,1) -- (2.5,0) -- cycle;
        \draw[red] (0,0)--++(-0.5,1);
        \draw (-0.1,0.55) node{\small $\bullet$} to[out = 80, in = 200, looseness = 1.4] node[midway, rotate = -10]{\tiny $\blacktriangleright$}node[midway,above]{\footnotesize $Y$}(1.3,0.9);
        \node[rectangle, fill=white,  inner sep = 5pt, anchor = west] at (1.3,0.9) {$\hspace{0.5cm}\Gamma' \hspace{1cm}$};
        \node[rightymissy,  inner sep = 5pt, anchor = west] at (1.3,0.9) {$\hspace{0.5cm}\Gamma' \hspace{0.5cm}$};
        \node at (2,1.5){$\Sigma$};
        \fill[gray, opacity = 0.2] (0,0.8) -- (-0.5,1.8) -- (2,1.8) -- (2.5,0.8) -- cycle;
        \fill[gray, opacity = 0.1] (0,0) -- (-0.5,1) --(-0.5,1.8) -- (2,1.8) --(2.5,0.8) -- (2.5,0) -- cycle;
        \fill[gray, opacity = 0.1] (0,0) rectangle (2.5,0.8);
\end{tikzpicture}
=
\begin{tikzpicture}[yscale = 1.5, xscale = 1.5, baseline = 35pt]
        \fill[gray, opacity = 0.2] (0,0) -- (-0.5,1) -- (2,1) -- (2.5,0) -- cycle;
        \draw[red] (0,0)--++(-0.5,1);
        \draw (0.1,0.55) node{\small $\bullet$} to[out = 80, in = 200, looseness = 1.4] node[midway, rotate = -10]{\tiny $\blacktriangleright$}node[midway,above]{\footnotesize $Y$}(1.3,0.9);
        \node[rectangle, fill=white,  inner sep = 5pt, anchor = west] at (1.3,0.9) {$\hspace{0.5cm}\Gamma' \hspace{1cm}$};
        \node[rightymissy,  inner sep = 5pt, anchor = west] at (1.3,0.9) {$\hspace{0.5cm}\Gamma' \hspace{0.5cm}$};
    \begin{scope}[yshift = 0.8cm]
        \draw (-0.1,-0.25)node{\small $\bullet$} -- (-0.1,0.55)  to[out = 90, in = 160, looseness = 1.4] node[midway, rotate = 0]{\tiny $\blacktriangleright$}node[midway,above]{\footnotesize $X$}(1.3,0.9);
        \node[rectangle, fill=white,  inner sep = 5pt, anchor = west] at (1.3,0.9) {$\hspace{0.5cm}\Gamma \hspace{1cm}$};
        \node[rightymissy,  inner sep = 5pt, anchor = west] at (1.3,0.9) {$\hspace{0.5cm}\Gamma \hspace{0.5cm}$};
        \fill[gray, opacity = 0.2] (0,0.8) -- (-0.5,1.8) -- (2,1.8) -- (2.5,0.8) -- cycle;
        \node at (2,1.5){$\Sigma$};
    \end{scope}
        \fill[gray, opacity = 0.1] (0,0) -- (-0.5,1) --(-0.5,2.6) -- (2,2.6) --(2.5,1.6) -- (2.5,0) -- cycle;
        \fill[gray, opacity = 0.1] (0,0) rectangle (2.5,1.6);
\end{tikzpicture}
    \caption{The algebra structure of the internal skein algebra}
    \label{fig:algStrSkInt}
\end{figure}
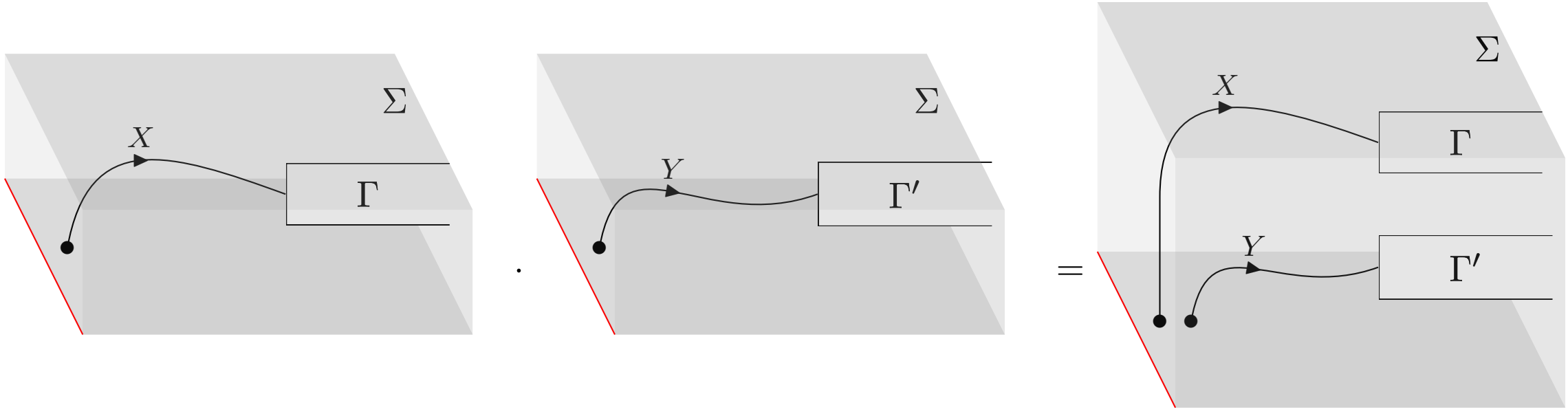
\begin{proof}
  This follows from \cite{BHskcat} and the coend calculus discussed in Section \ref{sec:background}.
First, by the co-Yoneda lemma and \eqref{eq:int-alg-presheaf}
   \begin{equation}\label{eq:internal-alg-coend-I}
     \Sk_{\II}^{int}(\Sigma) \simeq \int^{X\in \II} X \otimes \Sk_{\II}^{int}(\Sigma)(X) \simeq \int^{X\in \II} X \otimes \Hom_{\int_\Sigma\widehat \II}(X\rhd \Dist_\Sigma,\Dist_\Sigma)
    \end{equation}
    Next, $\int_\Sigma \widehat{\II} \simeq \widehat{\SkCat_\II(\Sigma)}$, and hom-spaces in the skein category are given by relative skein modules. We have
    \begin{equation}
        \Hom_{\int_\Sigma\widehat \II}(X\rhd \Dist_\Sigma,\Dist_\Sigma) \simeq \Sk_\II(\Sigma\times [0,1]; X , \emptyset),
    \end{equation}
    and \eqref{eq:coend-for-int-alg} follows immediately.
\end{proof}

\begin{example}\label{ex:statedskeindescription}
    If $\AA = C{-}\comod^{fd}$ and $\II = \Proj(\AA)$ as in Example \ref{ex:C-comod}, we have $\widehat\II\simeq C{-}\comod$ and the internal skein algebra is a possibly infinite-dimensional $C$-comodule more commonly known as the \textit{stated skein algebra}.  
    
    In this case the coend above has a more explicit description. As a vector space, it is spanned by pairs $(s,\Gamma)\in X \otimes \Sk_\II(\Sigma\times[0,1];X,\emptyset)$ of a skein $\Gamma$ with boundary $X$ and a state $s\in X$, modulo the \textit{boundary skein relations} (i.e. the coend relations) graphically given by 
    \begin{equation}\label{eq:boundary_skein_relation}
\begin{tikzpicture}[yscale = 1.5, xscale = 1.5, baseline = 15pt]
        \fill[gray, opacity = 0.2] (0,0) -- (-0.5,1) -- (2,1) -- (2.5,0) -- cycle;
        \draw[red] (0,0)--++(-0.5,1);
        \draw (-0.1,0.55) node{\small $\bullet$} node[below]{\small $s$} to[out = 80, in = -100]node[pos = 0.4, rotate = 50]{\tiny $\blacktriangleright$}node[midway,left]{\footnotesize $X$} (0.2,1)  node[rectangle, draw, fill=white]{$f$} to[out = 90, in = 190, looseness = 1.4] node[midway, rotate = -30]{\tiny $\blacktriangleright$}node[midway,above]{\footnotesize $Y$}(1.3,0.9);
        \node[rectangle, fill=white,  inner sep = 5pt, anchor = west] at (1.3,0.9) {$\hspace{0.5cm}\Gamma \hspace{1cm}$};
        \node[rightymissy,  inner sep = 5pt, anchor = west] at (1.3,0.9) {$\hspace{0.5cm}\Gamma \hspace{0.5cm}$};
        \node at (2,1.5){$\Sigma$};
        \fill[gray, opacity = 0.2] (0,0.8) -- (-0.5,1.8) -- (2,1.8) -- (2.5,0.8) -- cycle;
        \fill[gray, opacity = 0.1] (0,0) -- (-0.5,1) --(-0.5,1.8) -- (2,1.8) --(2.5,0.8) -- (2.5,0) -- cycle;
        \fill[gray, opacity = 0.1] (0,0) rectangle (2.5,0.8);
\end{tikzpicture} \sim
\begin{tikzpicture}[yscale = 1.5, xscale = 1.5, baseline = 15pt]
        \fill[gray, opacity = 0.2] (0,0) -- (-0.5,1) -- (2,1) -- (2.5,0) -- cycle;
        \draw[red] (0,0)--++(-0.5,1);
        \draw (-0.1,0.55) node{\small $\bullet$} node[below]{\small $\quad f(s)$} to[out = 80, in = 190, looseness = 1.4] node[midway, rotate = -10]{\tiny $\blacktriangleright$}node[midway,above]{\footnotesize $Y$}(1.3,0.9);
        \node[rectangle, fill=white,  inner sep = 5pt, anchor = west] at (1.3,0.9) {$\hspace{0.5cm}\Gamma \hspace{1cm}$};
        \node[rightymissy,  inner sep = 5pt, anchor = west] at (1.3,0.9) {$\hspace{0.5cm}\Gamma \hspace{0.5cm}$};
        \node at (2,1.5){$\Sigma$};
        \fill[gray, opacity = 0.2] (0,0.8) -- (-0.5,1.8) -- (2,1.8) -- (2.5,0.8) -- cycle;
        \fill[gray, opacity = 0.1] (0,0) -- (-0.5,1) --(-0.5,1.8) -- (2,1.8) --(2.5,0.8) -- (2.5,0) -- cycle;
        \fill[gray, opacity = 0.1] (0,0) rectangle (2.5,0.8);
\end{tikzpicture}
    \end{equation}
    See also \cite[Rmk. 2.22]{GJS} and \cite[Sec. 2.6]{BrownJordanParabolicSkein}. 

    One difference with the literature, examined in Section \ref{sec:statedskein}, is that we only consider boundary points $X\in\II$ in the ideal. 
\end{example}

\begin{remark}
    By construction, $\Hom_{\widehat\II}(\unit_{\widehat\II},\Sk_\II^{int}(\Sigma)) = \End(\Dist_\Sigma)$ is the modified skein algebra. When $\II=\AA$, the unit $\unit_{\widehat\II}$ is represented as a functor by the object $\unit$, and so this is simply the usual skein algebra $\Hom_{\widehat\AA}(\unit_{\widehat\AA},\Sk_\AA^{int}(\Sigma)) = \Sk_\AA(\Sigma\times I;\emptyset)$.
\end{remark}

Theorem \ref{thm:internal-alg-coend} gives a framework for generalising to three-manifolds. We adapt \cite[Def. 2.26]{GJS} to the non-semisimple setting.
\begin{definition}[\it internal skein module]\label{def:internalskeinmodule}
  Fix a compact oriented three manifold $M$ and decomposition $\partial M = \Sigma \cup R$ of its boundary. To match our drawings, we will assume that $\Sigma$ is oriented with \textit{incoming} normal.
  As before, a disk insertion $\Dd \sqcup \Sigma \hookrightarrow \Sigma$ allows us to identify objects of $\II$ with labellings of $\partial M$.
  The \emph{internal skein module} of $M$ is the presheaf
  \begin{equation}
    \Sk_\II^{int}(M) = \int^{X \in \II} X\otimes \Sk_\II(M; X)
  \end{equation}
  It is a right module over $\Sk_\II^{int}(\Sigma)$ with action
  $$\rhd : \Sk_\II^{int}(M) \otimes \Sk_\II^{int}(\Sigma) \to \Sk_\II^{int}(M) $$
  given by the appropriate analogue of Figure \ref{fig:algStrSkInt}.
\end{definition}

\section[Comparing A and I constructions]{Comparing $\AA$ and $\II$ constructions}\label{sec:comparing}

\subsection{Properties of inclusion and restriction}\label{sec:inclusion-res-free-cocomp}

Inclusion and restriction provide a pair of adjoint functors between $\widehat{\II}$ and $\widehat{\AA}$ which will feature prominently in the following sections.
\begin{definition}[$\widehat{\iota}$ and $\Res$]
    The inclusion $\iota:\II\to\AA$ induces a cocontinuous full inclusion 
    \begin{equation}
    \widehat\iota:\widehat\II\to \widehat\AA.
    \end{equation}
    It has a right adjoint, see \cite[Sec. 2.1]{DuggerSheavesHomotopy}, given by the restriction of presheaves $\Res: \widehat\AA\to \widehat\II.$ 
\end{definition}

As discussed in the Introduction and Example \ref{ex:C-comod}, in a large family of important examples the category $\widehat{\II}$ admits a concrete description in terms of modules or comodules, while $\widehat{\AA}$ remains poorly understood. In this section we establish some salient properties of the adjunct pair $\widehat\iota : \widehat\II \rightleftarrows \widehat\AA : \Res$. The reader is encouraged to skim through this section on a first reading and refer back to it as necessary.

The presentable category $\widehat\II$ is monoidal \cite[Thm. 2.9]{BHskcat}, with product given as follows:
First, since $\II$ is a tensor ideal, the product on $\AA$ restricts to a functor $\II \times \II \to \II$. This then extends to $\widehat{\II} \times \widehat{\II} \to \widehat{\II}$ via the coend construction
\begin{equation}\label{eq:presheaf-product}
  f\otimes g := \int^{P,Q \in \II} f(P)\otimes g(Q) \otimes \Hom(-,P\otimes Q).
\end{equation}
The fact that $\unit_{\widehat\II} = \Res(\unit)$, i.e. $\Hom_\AA(-,\unit_\AA)$ restricted to $\II^{op}$, is proven topologically in \cite{BHskcat}. We give here an algebraic version of the proof based on coend calculus.
\begin{proposition}\label{prop:Res1istheunitofIIhat}
    The presheaf $\Res(\unit_{\widehat\AA})$ is a monoidal unit in $\widehat\II$. 
\end{proposition}
\begin{proof}
We will write down the left unitor $\Res(\unit)\otimes g \to g$ and its inverse. The right unitor and its inverse are similarly defined. By cocontinuity, it suffices to provide these for $g = \Hom(-,R)$ a representable presheaf. According to \eqref{eq:presheaf-product}, the product is
\begin{equation}\label{eq:res-unit-is-unit-1}
    \begin{aligned}
        \Res(\unit_{\widehat\AA})\otimes g &:= \int^{P,Q\in \II}\hspace{-1ex} \Res(\unit_{\widehat\AA})(P)\otimes g(Q) \otimes \Hom(-,P\otimes Q) \\ &\simeq \int^{P,Q\in \II}\hspace{-1ex} \Hom_\AA(\iota(P),\unit_\AA),\otimes \Hom_\II(Q,R) \otimes \Hom(-,P\otimes Q).
    \end{aligned}
\end{equation}
Given a summand $\left(\iota(P)\xrightarrow{k} \unit_\AA\right)\otimes\left(Q\xrightarrow{m} R\right)\otimes\left(X \xrightarrow{n} P\otimes Q\right)$ of \eqref{eq:res-unit-is-unit-1} (here $X$ is allowed to vary), we can form the composition
\begin{equation}\label{eq:res-unit-unitor}
   \iota(X) \xrightarrow{\iota(n)} \iota(P\otimes Q) \simeq \iota(P)\otimes \iota(Q) \xrightarrow{k\otimes \iota(m)}\unit_\AA\otimes \iota(R) \simeq \iota(R),
\end{equation}
to get a natural transformation $\Res(\unit)\otimes g \to \Hom_\AA(\iota(-),\iota(R))\simeq g$.
Here we've used that $\II$ is a full subcategory, i.e. $\Hom_\AA(\iota(X),\iota(R)) \simeq \Hom_\II(X,R)$.
The natural transformation \eqref{eq:res-unit-unitor} is given diagrammatically by  
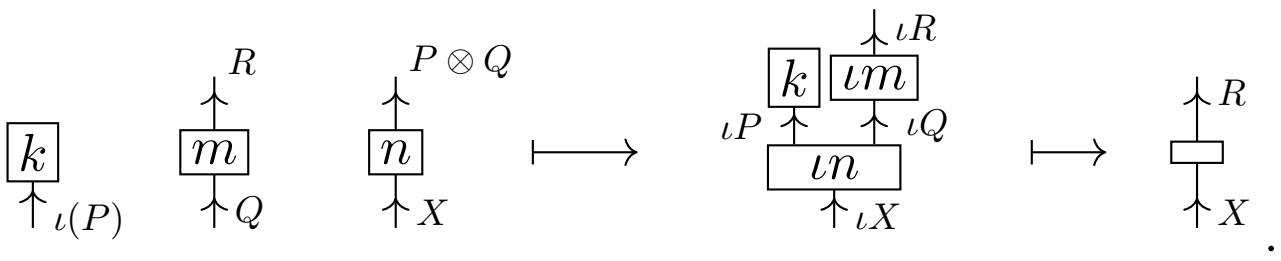
\begin{equation}
    \begin{tikzpicture}
        \draw[decoration={markings,mark=at position .5 with {\arrow{>}}},postaction=decorate]
            (0,0) --
                node[rectangle,pos=1,draw,fill=white,inner sep=2pt] {$k$}
                node[right,pos=.1,scale=.7,xshift=2pt] {$\iota(P)$}
            +(90:.5);
        \draw[decoration={markings,mark=at position 0.9 with {\arrow{>}},mark=at position .2 with {\arrow{>}}},postaction=decorate]
            (1.2,0) --
                node[rectangle,pos=.5,draw,fill=white,inner sep=2pt] {$m$}
                node[right,pos=.1,scale=.7,xshift=2pt] {$Q$}
                node[right,pos=1.1,scale=.7] {$R$}
            +(90:1);    
        \draw[decoration={markings,mark=at position 0.9 with {\arrow{>}},mark=at position .2 with {\arrow{>}}},postaction=decorate]
            (2.4,0) --
                node[rectangle,pos=.5,draw,fill=white,inner sep=2pt] {$n$}
                node[right,pos=.1,scale=.7,xshift=2pt] {$X$}
                node[right,pos=1.1,scale=.7] {$P \otimes Q$}
            +(90:1);

        \draw[|->] (3.3,.5) -- +(0:.7);
        
        \begin{scope}[xshift=53mm,decoration={markings,mark=at position .5 with {\arrow{>}}}]
            \draw[postaction=decorate] (0,0) --
                node[rectangle,pos=1,draw,fill=white,inner sep=2pt,name=n] {$\hspace{2mm}\iota n\hspace{2mm}$}
                node[right,pos=.2,scale=.7,xshift=2pt] {$\iota X$}
                +(90:.4);
            \draw[postaction=decorate] (node cs:name=n,angle=30) --
                node[right,pos=.3,scale=.7,xshift=5pt] {$\iota Q$}
                node (m) [rectangle,pos=1.1,draw,fill=white,inner sep=2pt] {$\iota m$}
            +(90:.4);
            \draw[postaction=decorate] (node cs:name=n,angle=150) --
                node[left,pos=.3,scale=.7,xshift=-5pt] {$\iota P$}
                node [rectangle,pos=1.1,draw,fill=white,inner sep=2pt] {$k$}
            +(90:.4) coordinate (k);

            \draw[postaction=decorate] (node cs:name=m,anchor=north) --
                node[right,pos=.6,scale=.7,xshift=2pt] {$\iota R$}
            +(90:.3);
        \end{scope}

        \draw[|->] (6.6,.5) -- +(0:.5);

        \begin{scope}[xshift=65mm]
        \draw[decoration={markings,mark=at position 0.9 with {\arrow{>}},mark=at position .2 with {\arrow{>}}},postaction=decorate]
            (1.2,0) --
                node[rectangle,pos=.5,draw,fill=white,inner sep=2pt] {$\hspace{2mm}$}
                node[right,pos=.1,scale=.7,xshift=2pt] {$X$}
                node[right,pos=.9,scale=.7,xshift=2pt] {$R$}
            +(90:1);  
        \end{scope}
    \end{tikzpicture}.
\end{equation}
Here the unlabelled box on the right-most diagram is the unique homomorphism given by fullness of $\II \hookrightarrow \AA$.
    The inverse $g \to \Res(\unit_{\widehat\AA})\otimes g$ of the natural transformation induced by \eqref{eq:res-unit-unitor} is itself induced by the linear transformation
    \begin{equation}\label{eq:res-unitor-inverse}
        \begin{aligned}
            \Hom(X,R) &\longrightarrow \Hom(\iota X\otimes \iota X^*,\unit_\AA) \otimes \Hom(X,R)\otimes \Hom(\iota X,\iota X\otimes \iota X^* \otimes \iota X) \\
            m &\longmapsto \mathrm{ev}_{\iota X} \otimes m \otimes \left(\iota(\id_{X}) \otimes \mathrm{coev}_{\iota X}\right),
        \end{aligned}
    \end{equation}
    which extends to a natural transformation $g \Rightarrow \Res(\unit_{\widehat\AA})\otimes g$ by setting $P=X\otimes X^*$ and $Q=X$ in \eqref{eq:res-unit-is-unit-1}. Here we are relying on the fact that $X \in \II \Leftrightarrow X^* \in \II$ and again on the fullness of $\iota :\II \hookrightarrow \AA$. In diagrammatics,
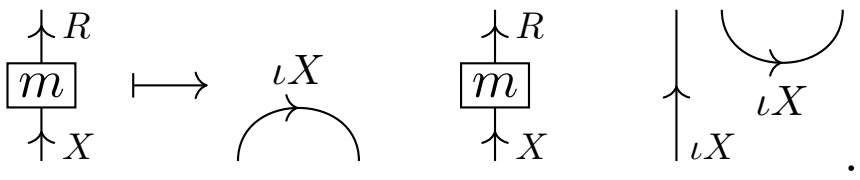
\begin{equation}
    \begin{tikzpicture}
        \draw[decoration={markings,mark=at position 0.9 with {\arrow{>}},mark=at position .2 with {\arrow{>}}},postaction=decorate]
            (0,0) --
                node[rectangle,pos=.5,draw,fill=white,inner sep=2pt] {$m$}
                node[right,pos=.1,scale=.7,xshift=2pt] {$X$}
                node[right,pos=.9,scale=.7,xshift=2pt] {$R$}
            +(90:1);  

            \draw[|->] (.6,.5) -- + (0:.5);

            \begin{scope}[xshift=13mm]
                \draw[decoration={markings,mark=at position 0.5 with {\arrow{>}}},postaction=decorate] (0,0) to [looseness=1.5,out=90,in=90] node[above,scale=.8,pos=.5,yshift=2pt] {$\iota X$} (.8,0);
                \draw[decoration={markings,mark=at position 0.9 with {\arrow{>}},mark=at position .2 with {\arrow{>}}},postaction=decorate]
                (1.7,0) --
                    node[rectangle,pos=.5,draw,fill=white,inner sep=2pt] {$m$}
                    node[right,pos=.1,scale=.7,xshift=2pt] {$X$}
                    node[right,pos=.9,scale=.7,xshift=2pt] {$R$}
                +(90:1);

                \draw[decoration={markings,mark=at position 0.5 with {\arrow{>}}},postaction=decorate] (2.9,0) -- node[right,pos=.1,scale=.7] {$\iota X$} +(90:1);
                \draw[decoration={markings,mark=at position 0.5 with {\arrow{>}}},postaction=decorate] (3.2,1) to [looseness=1.5,out=-90,in=-90] node[below,scale=.8,pos=.5,yshift=-2pt] {$\iota X$} +(0:.8);
            \end{scope}
    \end{tikzpicture}.
\end{equation}

    We can compose the morphisms in \eqref{eq:res-unitor-inverse} as in \eqref{eq:res-unit-unitor} to confirm that this is indeed the inverse of our candidate unitor. The $g \to \Res(\unit_{\widehat\AA})\otimes g \to g$ direction gives
    \begin{equation}\label{eq:res-unitor-inverse-2}
        \iota X \xrightarrow{\iota(\id_X)\otimes \mathrm{coev}_{\iota X}} \iota X \otimes \iota X^* \otimes \iota X \xrightarrow{\mathrm{ex}_{\iota X}\otimes \iota m} \unit_\AA \otimes \iota R \simeq \iota R.
    \end{equation}
    The composition \eqref{eq:res-unitor-inverse-2} is equivalent to $\iota(m)$ by the snake identity for evaluation and coevaluation. Diagrammatically,
    
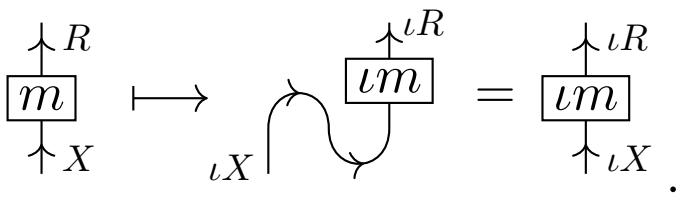
\begin{equation}
        \begin{tikzpicture}
            \draw[decoration={markings,mark=at position 0.9 with {\arrow{>}},mark=at position .2 with {\arrow{>}}},postaction=decorate]
            (0,0) --
                node[rectangle,pos=.5,draw,fill=white,inner sep=2pt] {$m$}
                node[right,pos=.1,scale=.7,xshift=2pt] {$X$}
                node[right,pos=.9,scale=.7,xshift=2pt] {$R$}
            +(90:1);  

            \draw[|->] (.6,.5) -- + (0:.5);

            \begin{scope}[xshift=15mm]
                \draw[decoration={markings,
                    mark=at position 0.275 with {\arrow{>}},
                    mark=at position 0.575 with {\arrow{>}},
                    mark=at position 0.98 with {\arrow{>}}
                },postaction=decorate]
                (0,0) -- node[left,pos=.15,scale=.7] {$\iota X$} ++(90:.3)
                    to [out=90,in=90,looseness=2] ++(0:.4)
                    to [out=-90,in=-90,looseness=2] ++(0:.4)
                    -- node[pos=.45,rectangle,draw,fill=white,inner sep=2pt] {$\iota m$} node[right,pos=1,scale=.7] {$\iota R$} +(90:.7); 
            \end{scope}
            \node at (3,.5) {$=$};

            \draw[decoration={markings,mark=at position 0.9 with {\arrow{>}},mark=at position .2 with {\arrow{>}}},postaction=decorate]
            (3.6,0) --
                node[rectangle,pos=.5,draw,fill=white,inner sep=2pt] {$\iota m$}
                node[right,pos=.1,scale=.7,xshift=2pt] {$\iota X$}
                node[right,pos=.9,scale=.7,xshift=2pt] {$\iota R$}
            +(90:1); 
        \end{tikzpicture}.
    \end{equation}
    Appealing as usual to the fullness of $\II \hookrightarrow \AA$, we conclude that the composition is the identity natural transformation $g \to g$. In the $\Res(\unit_{\widehat\AA})\otimes g \to g \to  \Res(\unit_{\widehat\AA})\otimes g$ direction, we must appeal to some coend relations. We present only the diagrammatic version of this computation, leaving it to an interested reader to make the translation to algebra.
    
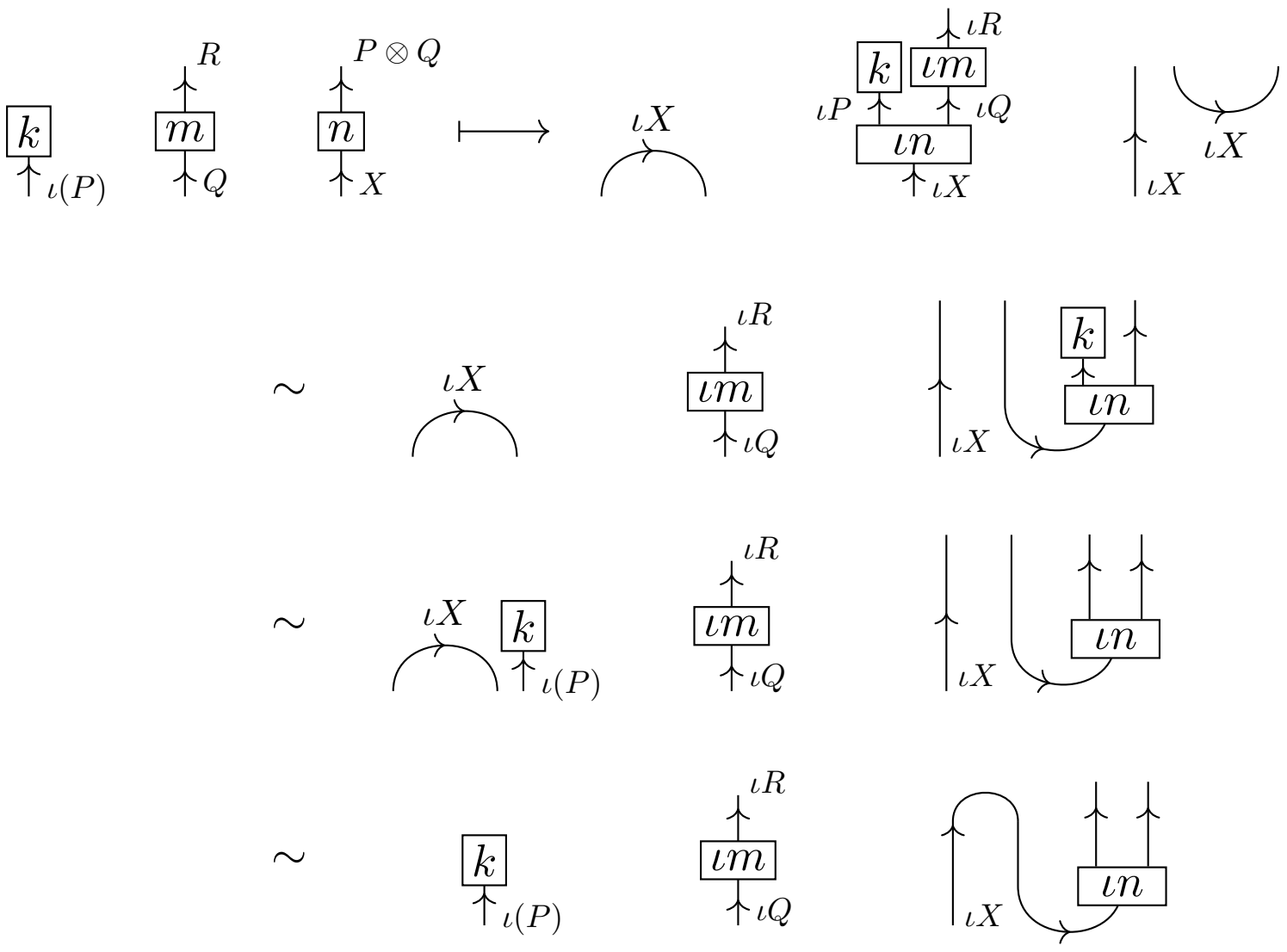
\begin{equation}\label{eq:res-unit-coend-computation}
        \begin{aligned}
    % BIG COEND COMPUTATION
        \begin{tikzpicture}
            \draw[decoration={markings,mark=at position .5 with {\arrow{>}}},postaction=decorate]
            (0,0) --
                node[rectangle,pos=1,draw,fill=white,inner sep=2pt] {$k$}
                node[right,pos=.1,scale=.7,xshift=2pt] {$\iota(P)$}
            +(90:.5);
        \draw[decoration={markings,mark=at position 0.9 with {\arrow{>}},mark=at position .2 with {\arrow{>}}},postaction=decorate]
            (1.2,0) --
                node[rectangle,pos=.5,draw,fill=white,inner sep=2pt] {$m$}
                node[right,pos=.1,scale=.7,xshift=2pt] {$Q$}
                node[right,pos=1.1,scale=.7] {$R$}
            +(90:1);    
        \draw[decoration={markings,mark=at position 0.9 with {\arrow{>}},mark=at position .2 with {\arrow{>}}},postaction=decorate]
            (2.4,0) --
                node[rectangle,pos=.5,draw,fill=white,inner sep=2pt] {$n$}
                node[right,pos=.1,scale=.7,xshift=2pt] {$X$}
                node[right,pos=1.1,scale=.7] {$P \otimes Q$}
            +(90:1);

        \draw[|->] (3.3,.5) -- coordinate[pos=.5] (mapsto) +(0:.7);

        \begin{scope}[xshift=44mm]
            \draw[decoration={markings,mark=at position 0.5 with {\arrow{>}}},postaction=decorate] (0,0) to [looseness=1.5,out=90,in=90] node[above,scale=.8,pos=.5,yshift=2pt] {$\iota X$} (.8,0);
        \end{scope}
        \begin{scope}[xshift=68mm,decoration={markings,mark=at position .5 with {\arrow{>}}}]
            \draw[postaction=decorate] (0,0) --
                node[rectangle,pos=1,draw,fill=white,inner sep=2pt,name=n] {$\hspace{2mm}\iota n\hspace{2mm}$}
                node[right,pos=.2,scale=.7,xshift=2pt] {$\iota X$}
                +(90:.4);
            \draw[postaction=decorate] (node cs:name=n,angle=30) --
                node[right,pos=.3,scale=.7,xshift=5pt] {$\iota Q$}
                node (m) [rectangle,pos=1.1,draw,fill=white,inner sep=2pt] {$\iota m$}
            +(90:.4);
            \draw[postaction=decorate] (node cs:name=n,angle=150) --
                node[left,pos=.3,scale=.7,xshift=-5pt] {$\iota P$}
                node [rectangle,pos=1.1,draw,fill=white,inner sep=2pt] {$k$}
            +(90:.4) coordinate (k);

            \draw[postaction=decorate] (node cs:name=m,anchor=north) --
                node[right,pos=.6,scale=.7,xshift=2pt] {$\iota R$}
            +(90:.3);
        \end{scope}
        \begin{scope}[xshift=85mm]
            \draw[decoration={markings,mark=at position 0.5 with {\arrow{>}}},postaction=decorate] (0,0) -- node[right,pos=.1,scale=.7] {$\iota X$} +(90:1);
            \draw[decoration={markings,mark=at position 0.5 with {\arrow{>}}},postaction=decorate] (.3,1) to [looseness=1.5,out=-90,in=-90] node[below,scale=.8,pos=.5,yshift=-2pt] {$\iota X$} +(0:.8);
        \end{scope}

        % SECOND LINE
        \begin{scope}[yshift=-15mm,xshift=20mm]
        \path (0,0) coordinate (sim1)  node {$\sim$}; 

        % ev
        \draw[decoration={markings,mark=at position 0.5 with {\arrow{>}}},postaction=decorate] ($(sim1)+(9.5mm,-.5)$) to [looseness=1.5,out=90,in=90] node[above,scale=.8,pos=.5,yshift=2pt] {$\iota X$} +(.8,0) coordinate (coend-11);
        
        % m
        \draw[decoration={markings,mark=at position 0.9 with {\arrow{>}},mark=at position .2 with {\arrow{>}}},postaction=decorate]
            ($(coend-11)+(16mm,0)$) coordinate (coend-12) --
                node[rectangle,pos=.5,draw,fill=white,inner sep=2pt] {$\iota m$}
                node[right,pos=.1,scale=.7,xshift=2pt] {$\iota Q$}
                node[right,pos=1.1,scale=.7] {$\iota R$}
            +(90:1) ;   
        
        % coev monster
            \draw[decoration={markings,mark=at position 0.5 with {\arrow{>}}},postaction=decorate] ($(coend-12)+(16.5mm,0)$) coordinate (coend-13) -- node[right,pos=.1,scale=.7] {$\iota X$} +(90:12mm);
            \draw[decoration={markings,mark=at position 0.65 with {\arrow{>}}},postaction=decorate] ($(coend-13) +(5mm,12mm)$) to ++(0,-8mm) to [looseness=1.5,out=-90,in=-90] %node[below,scale=.8,pos=.5,yshift=-2pt] {$\iota X$}
            ++(0:.8) node[rectangle,draw,fill=white,inner sep=2pt] (coend-1-in) {$\hspace{1mm}\iota n\hspace{1mm}$} ;
            \draw[decoration={markings,mark=at position 0.7 with {\arrow{>}}},postaction=decorate] ($(coend-1-in.north)+(0:2mm)$) to ++(90:6.5mm);
            \draw[decoration={markings,mark=at position 0.7 with {\arrow{>}}},postaction=decorate] ($(coend-1-in.north)+(0:-2mm)$) to ++(90:2mm) coordinate (coend-1-k);
            
            \node[draw,fill=white,inner sep=2pt] at ($(coend-1-k)+(90:2mm)$) {$k$};
        \end{scope}

        % THIRD LINE
        \begin{scope}[]
            \path ($(sim1)+(0,-18mm)$) coordinate (sim2) node {$\sim$};

        % ev and k
        \draw[decoration={markings,mark=at position 0.5 with {\arrow{>}}},postaction=decorate] ($(sim2)+(8mm,-.5)$) to [looseness=1.5,out=90,in=90] node[above,scale=.8,pos=.5,yshift=2pt] {$\iota X$} +(.8,0) coordinate (coend-21);
        \draw[decoration={markings,mark=at position .5 with {\arrow{>}}},postaction=decorate]
            ($(coend-21)+(2mm,0)$) --
                node[rectangle,pos=1,draw,fill=white,inner sep=2pt] {$k$}
                node[right,pos=.1,scale=.7,xshift=2pt] {$\iota(P)$}
            ++(90:.5) coordinate (coend-22);
        
        % m
        \draw[decoration={markings,mark=at position 0.9 with {\arrow{>}},mark=at position .2 with {\arrow{>}}},postaction=decorate]
            ($(coend-22)+(16mm,-5mm)$) coordinate (coend-23) --
                node[rectangle,pos=.5,draw,fill=white,inner sep=2pt] {$\iota m$}
                node[right,pos=.1,scale=.7,xshift=2pt] {$\iota Q$}
                node[right,pos=1.1,scale=.7] {$\iota R$}
            +(90:1) ;   
        
        % coev monster
            \draw[decoration={markings,mark=at position 0.5 with {\arrow{>}}},postaction=decorate] ($(coend-23)+(16.5mm,0)$) coordinate (coend-24) -- node[right,pos=.1,scale=.7] {$\iota X$} +(90:12mm);
            \draw[decoration={markings,mark=at position 0.65 with {\arrow{>}}},postaction=decorate] ($(coend-24) +(5mm,12mm)$) to ++(0,-8mm) to [looseness=1.5,out=-90,in=-90] %node[below,scale=.8,pos=.5,yshift=-2pt] {$\iota X$}
            ++(0:.8) node[rectangle,draw,fill=white,inner sep=2pt] (coend-2-in) {$\hspace{1mm}\iota n\hspace{1mm}$} ;
            \draw[decoration={markings,mark=at position 0.7 with {\arrow{>}}},postaction=decorate] ($(coend-2-in.north)+(0:2mm)$) to ++(90:6.5mm);
            \draw[decoration={markings,mark=at position 0.7 with {\arrow{>}}},postaction=decorate] ($(coend-2-in.north)+(0:-2mm)$) to ++(90:6.5mm);
        \end{scope}

        % FORTH LINE
        \begin{scope}
            \path ($(sim2)+(0,-18mm)$) coordinate (sim3) node {$\sim$};

        % k
        \draw[decoration={markings,mark=at position .5 with {\arrow{>}}},postaction=decorate]
            ($(sim3)+(15mm,-.5)$) --
                node[rectangle,pos=1,draw,fill=white,inner sep=2pt] {$k$}
                node[right,pos=.1,scale=.7,xshift=2pt] {$\iota(P)$}
            ++(90:.5) coordinate (coend-31);
        
        % m
        \draw[decoration={markings,mark=at position 0.9 with {\arrow{>}},mark=at position .2 with {\arrow{>}}},postaction=decorate]
            ($(coend-31)+(19.5mm,-5mm)$) coordinate (coend-32) --
                node[rectangle,pos=.5,draw,fill=white,inner sep=2pt] {$\iota m$}
                node[right,pos=.1,scale=.7,xshift=2pt] {$\iota Q$}
                node[right,pos=1.1,scale=.7] {$\iota R$}
            +(90:1) ;   
        
        % coev monster
            \draw[decoration={markings,mark=at position 0.5 with {\arrow{>}}},postaction=decorate] ($(coend-32)+(16.5mm,0)$) coordinate (coend-33) -- node[right,pos=.1,scale=.7] {$\iota X$} ++(90:8mm) to [out=90,in=90,looseness=1.5] ++(5mm,0);
            \draw[decoration={markings,mark=at position 0.65 with {\arrow{>}}},postaction=decorate] ($(coend-33) +(5mm,8mm)$) to ++(0,-5mm) to [looseness=1.5,out=-90,in=-90] %node[below,scale=.8,pos=.5,yshift=-2pt] {$\iota X$}
            ++(0:.8) node[rectangle,draw,fill=white,inner sep=2pt] (coend-3-in) {$\hspace{1mm}\iota n\hspace{1mm}$} ;
            \draw[decoration={markings,mark=at position 0.7 with {\arrow{>}}},postaction=decorate] ($(coend-3-in.north)+(0:2mm)$) to ++(90:6.5mm);
            \draw[decoration={markings,mark=at position 0.7 with {\arrow{>}}},postaction=decorate] ($(coend-3-in.north)+(0:-2mm)$) to ++(90:6.5mm);
        \end{scope}
        \end{tikzpicture}
        \end{aligned}
    \end{equation}
The three $\sim$ in \eqref{eq:res-unit-coend-computation} are all coend relations, and the last line is equivalent to $k\otimes m \otimes n$ by the snake identity for evaluation and coevaluation. We conclude that $\Res(\unit_{\widehat\AA})$ is the monoidal unit in $\widehat\II$. 
\end{proof}

The presheaf category $\widehat\AA$ likewise inherits a monoidal structure from that on $\AA$. The restriction functor respects these induced structures:
\begin{proposition}
    The functor $\Res :\widehat\AA \to \widehat\II$ is strong monoidal.
    \end{proposition}
\begin{proof}
    The functor $\Res$ is cocontinuous as its left adjoint $\widehat\iota$ preserves compact-projectives.

    Given presheaves $f,g \in \widehat\AA$, there is a canonical natural transformation $\Res f \otimes \Res g \to \Res(f\otimes g)$ which is induced via the coend description of each of these tensor products by the linear transformations
 \begin{equation}
  \begin{aligned}
   \Hom_\II(X,P\otimes Q) \otimes \Res f(P) \otimes \Res g(Q)&\longrightarrow 
     \Hom_\AA(\iota X,\iota P\otimes \iota Q) \otimes f(\iota P) \otimes g(\iota Q) \\
    k\otimes l \otimes m \hspace{0.87cm} &\longmapsto   \iota^*k\otimes l \otimes m 
  \end{aligned}
\end{equation}
Here we've used that the only difference between $\Res f \otimes \Res g$ and $\Res (f\otimes g)$ is that the former's defining coend is taken directly over $\II$, while the latter's is taken over $\AA$ and the resulting presheaf is afterwards restricted. 

The other direction $\Res(f\otimes g) \to \Res f \otimes \Res g$ is more involved and relies on rigidity. Without loss of generality, assume that $f = \Hom(-,D)$ and $g = \Hom(-,E)$ are representable functors.
Let $A,B \in \AA$ not necessarily in the image of $\iota$, and let $X \in \II$ vary. In what follows we will identify objects with their images under $\iota$.
Since $\II$ is a tensor ideal, $P:=X \otimes X^* \otimes A$ and $Q :=B \otimes X^* \otimes X$ are both in $\II$. Using this, we can write down a family of linear transformations
\begin{equation}
  \begin{aligned}
  %\int ^{A,B \in \AA}
  &\Hom_\AA(X,A\otimes B) \otimes f(A) \otimes g(B)\to
  %\int^{P,Q \in \II}
  \Hom_\II(X,P\otimes Q) \otimes f(P) \otimes g(Q)     \\
       &\begin{tikzpicture}[baseline=-10pt]
             \draw[decoration={markings,mark=at position 0.9 with {\arrow{>}},mark=at position .2 with {\arrow{>}}},postaction=decorate]
            (0,0) --
                node[rectangle,pos=.5,draw,fill=white,inner sep=2pt] {$k$}
                node[right,pos=.1,scale=.7,xshift=2pt] {$X$}
                node[right,pos=1.1,scale=.7] {$A\otimes B$}
            +(90:1);  
        \draw[decoration={markings,mark=at position 0.9 with {\arrow{>}},mark=at position .2 with {\arrow{>}}},postaction=decorate]
            (1.2,0) --
                node[rectangle,pos=.5,draw,fill=white,inner sep=2pt] {$l$}
                node[right,pos=.1,scale=.7,xshift=2pt] {$A$}
                node[right,pos=1.1,scale=.7] {$D$}
            +(90:1);    
        \draw[decoration={markings,mark=at position 0.9 with {\arrow{>}},mark=at position .2 with {\arrow{>}}},postaction=decorate]
            (2.4,0) --
                node[rectangle,pos=.5,draw,fill=white,inner sep=2pt] {$m$}
                node[right,pos=.1,scale=.7,xshift=2pt] {$B$}
                node[right,pos=1.1,scale=.7] {$E$}
            +(90:1);

        \draw[|->] (3.3,.5) -- coordinate[pos=.5] (mapsto) ++(0:.7) coordinate (end-mapsto);

        % AFTER COMPOSITION
        %% k
        \draw[decoration={markings,mark=at position 0.5 with {\arrow{>}}},postaction=decorate] ($(end-mapsto)+(4mm,-5mm)$) coordinate (coord-1-1) to node[pos=1,left,scale=.7] {$X$} ++ (0,1);
        
        \draw[decoration={markings,mark=at position 0.5 with {\arrow{>}}},postaction=decorate] ($(coord-1-1)+(3mm,1)$) to ++(0,-3mm) to[looseness=1.5,out=-90,in=-90]  ++(15mm,0) to node[right,pos=1,scale=.7] {$X$} ++(0,3mm) coordinate (coord-1-2);

        \draw[decoration={markings,mark=at position 0.5 with {\arrow{>}}},postaction=decorate] ($(coord-1-2)+(-3mm,0)$) to ++(0,-5mm) to[out=-90,in=-90,looseness=1.5] node[pos=1,draw,fill=white,inner sep=2pt] (k-1) {$\hspace{2pt} k\hspace{2pt}$} ++(-7mm,0) ;
        \draw[decoration={markings,mark=at position 0.6 with {\arrow{>}}},postaction=decorate] ($(k-1.north)+(4pt,0)$) to ++(0,3mm);
        \draw[decoration={markings,mark=at position 0.6 with {\arrow{>}}},postaction=decorate] ($(k-1.north)+(-4pt,0)$) to ++(0,3mm);

        %% l
        \draw[decoration={markings,mark=at position .5 with {\arrow{>}}},postaction=decorate]
            ($(coord-1-2)+(11mm,-1)$)
            to[out=90,in=90,looseness=1.5] node[above,pos=.3,scale=.7] {$X$}  ++(8mm,0) coordinate (coord-1-3);
            
        \draw[decoration={markings,mark=at position 0.9 with {\arrow{>}},mark=at position .2 with {\arrow{>}}},postaction=decorate] ($(coord-1-3)+(3mm,0)$) coordinate (coord-1-4)  --
                node[rectangle,pos=.5,draw,fill=white,inner sep=2pt] {$l$}
                node[right,pos=.1,scale=.7,xshift=2pt] {$A$}
                node[right,pos=1.1,scale=.7] {$D$}
            ++(90:1);

        %% m
        \draw[decoration={markings,mark=at position 0.9 with {\arrow{>}},mark=at position .2 with {\arrow{>}}},postaction=decorate]
            ($(coord-1-4)+(20mm,0)$) coordinate (coord-1-5) --
                node[rectangle,pos=.5,draw,fill=white,inner sep=2pt] {$m$}
                node[left,pos=.1,scale=.7,xshift=-2pt] {$B$}
                node[right,pos=1.1,scale=.7] {$E$}
            +(90:1);

        \draw[decoration={markings,mark=at position .5 with {\arrow{<}}},postaction=decorate] ($(coord-1-5)+(4mm,0)$) to[out=90,in=90,looseness=1.5] node[above,pos=.7,scale=.7] {$X$} ++(8mm,0);
        \end{tikzpicture}
  \end{aligned}
\end{equation}
which assemble into a natural transformation $\Res(f\otimes g) \to \Res f \otimes \Res g$.

We can check that $\Res(f\otimes g) \to \Res f \otimes \Res g$ and $\Res f \otimes \Res g \to \Res(f\otimes g)$ compose to the indentity, again using coend calculus. Suppressing the $\iota$ precomposition, the $\Res (f\otimes g) \to \Res(f\otimes g)$ composition gives
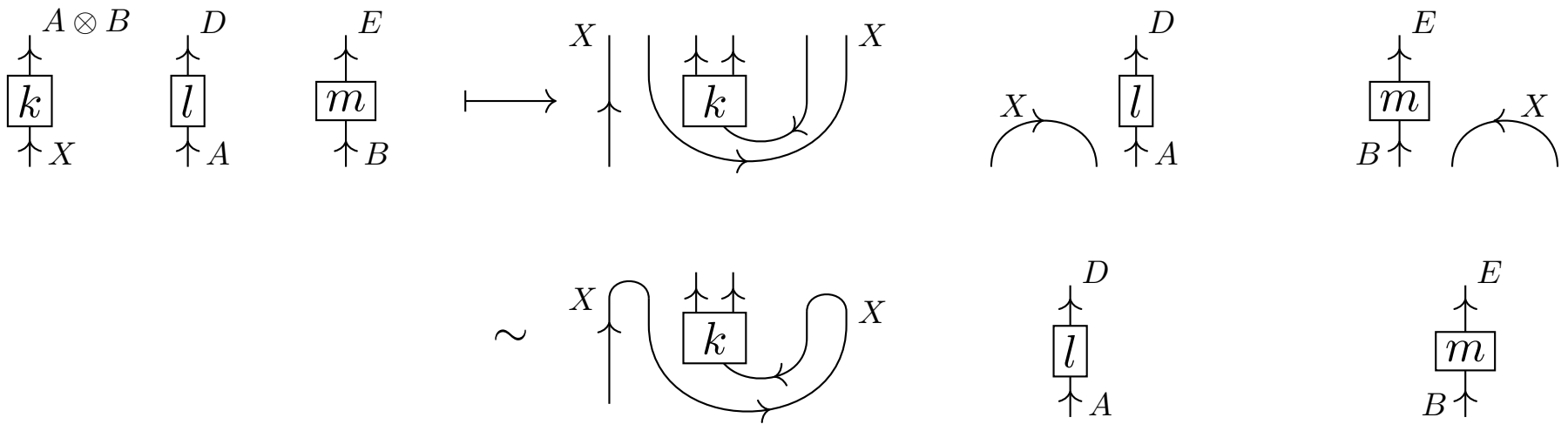
\begin{equation}
    \begin{aligned}
        \begin{tikzpicture}
             \draw[decoration={markings,mark=at position 0.9 with {\arrow{>}},mark=at position .2 with {\arrow{>}}},postaction=decorate]
            (0,0) --
                node[rectangle,pos=.5,draw,fill=white,inner sep=2pt] {$k$}
                node[right,pos=.1,scale=.7,xshift=2pt] {$X$}
                node[right,pos=1.1,scale=.7] {$A\otimes B$}
            +(90:1);  
        \draw[decoration={markings,mark=at position 0.9 with {\arrow{>}},mark=at position .2 with {\arrow{>}}},postaction=decorate]
            (1.2,0) --
                node[rectangle,pos=.5,draw,fill=white,inner sep=2pt] {$l$}
                node[right,pos=.1,scale=.7,xshift=2pt] {$A$}
                node[right,pos=1.1,scale=.7] {$D$}
            +(90:1);    
        \draw[decoration={markings,mark=at position 0.9 with {\arrow{>}},mark=at position .2 with {\arrow{>}}},postaction=decorate]
            (2.4,0) --
                node[rectangle,pos=.5,draw,fill=white,inner sep=2pt] {$m$}
                node[right,pos=.1,scale=.7,xshift=2pt] {$B$}
                node[right,pos=1.1,scale=.7] {$E$}
            +(90:1);

        \draw[|->] (3.3,.5) -- coordinate[pos=.5] (mapsto) ++(0:.7) coordinate (end-mapsto);

        % AFTER COMPOSITION
        %% k
        \draw[decoration={markings,mark=at position 0.5 with {\arrow{>}}},postaction=decorate] ($(end-mapsto)+(4mm,-5mm)$) coordinate (coord-1-1) to node[pos=1,left,scale=.7] {$X$} ++ (0,1);
        
        \draw[decoration={markings,mark=at position 0.5 with {\arrow{>}}},postaction=decorate] ($(coord-1-1)+(3mm,1)$) to ++(0,-3mm) to[looseness=1.5,out=-90,in=-90]  ++(15mm,0) to node[right,pos=1,scale=.7] {$X$} ++(0,3mm) coordinate (coord-1-2);

        \draw[decoration={markings,mark=at position 0.5 with {\arrow{>}}},postaction=decorate] ($(coord-1-2)+(-3mm,0)$) to ++(0,-5mm) to[out=-90,in=-90,looseness=1.5] node[pos=1,draw,fill=white,inner sep=2pt] (k-1) {$\hspace{2pt} k\hspace{2pt}$} ++(-7mm,0) ;
        \draw[decoration={markings,mark=at position 0.6 with {\arrow{>}}},postaction=decorate] ($(k-1.north)+(4pt,0)$) to ++(0,3mm);
        \draw[decoration={markings,mark=at position 0.6 with {\arrow{>}}},postaction=decorate] ($(k-1.north)+(-4pt,0)$) to ++(0,3mm);

        %% l
        \draw[decoration={markings,mark=at position .5 with {\arrow{>}}},postaction=decorate]
            ($(coord-1-2)+(11mm,-1)$)
            to[out=90,in=90,looseness=1.5] node[above,pos=.3,scale=.7] {$X$}  ++(8mm,0) coordinate (coord-1-3);
            
        \draw[decoration={markings,mark=at position 0.9 with {\arrow{>}},mark=at position .2 with {\arrow{>}}},postaction=decorate] ($(coord-1-3)+(3mm,0)$) coordinate (coord-1-4)  --
                node[rectangle,pos=.5,draw,fill=white,inner sep=2pt] {$l$}
                node[right,pos=.1,scale=.7,xshift=2pt] {$A$}
                node[right,pos=1.1,scale=.7] {$D$}
            ++(90:1);

        %% m
        \draw[decoration={markings,mark=at position 0.9 with {\arrow{>}},mark=at position .2 with {\arrow{>}}},postaction=decorate]
            ($(coord-1-4)+(20mm,0)$) coordinate (coord-1-5) --
                node[rectangle,pos=.5,draw,fill=white,inner sep=2pt] {$m$}
                node[left,pos=.1,scale=.7,xshift=-2pt] {$B$}
                node[right,pos=1.1,scale=.7] {$E$}
            +(90:1);

        \draw[decoration={markings,mark=at position .5 with {\arrow{<}}},postaction=decorate] ($(coord-1-5)+(4mm,0)$) to[out=90,in=90,looseness=1.5] node[above,pos=.7,scale=.7] {$X$} ++(8mm,0);

        % COEND RELATION - this is two in one!

        \node at ($(mapsto)+(0,-18mm)$) {$\sim$};
        %% k
        \draw[decoration={markings,mark=at position 0.5 with {\arrow{>}}},postaction=decorate] ($(end-mapsto)+(4mm,-5mm-18mm)$) coordinate (coord-2-1) to node[pos=1,left,scale=.7] {$X$} ++ (0,8mm) to[out=90,in=90,looseness=1.5] ++(3mm,0);
        
        \draw[decoration={markings,mark=at position 0.5 with {\arrow{>}}},postaction=decorate] ($(coord-2-1)+(3mm,8mm)$) to ++(0,-2mm) to[looseness=1.5,out=-90,in=-90]  ++(15mm,0) to node[right,pos=1,scale=.7] {$X$} ++(0,1mm) to [looseness=1.5,out=90,in=90] ++(-3mm,0) coordinate (coord-2-2);

        \draw[decoration={markings,mark=at position 0.5 with {\arrow{>}}},postaction=decorate] (coord-2-2) to ++(0,-2mm) to[out=-90,in=-90,looseness=1.5] node[pos=1,draw,fill=white,inner sep=2pt] (k-2) {$\hspace{2pt} k\hspace{2pt}$} ++(-7mm,0) ;
        \draw[decoration={markings,mark=at position 0.6 with {\arrow{>}}},postaction=decorate] ($(k-2.north)+(4pt,0)$) to ++(0,3mm);
        \draw[decoration={markings,mark=at position 0.6 with {\arrow{>}}},postaction=decorate] ($(k-2.north)+(-4pt,0)$) to ++(0,3mm);

        %% l
            
        \draw[decoration={markings,mark=at position 0.9 with {\arrow{>}},mark=at position .2 with {\arrow{>}}},postaction=decorate] ($(coord-2-2)+(20mm,-8mm)$) coordinate (coord-2-3)  --
                node[rectangle,pos=.5,draw,fill=white,inner sep=2pt] {$l$}
                node[right,pos=.1,scale=.7,xshift=2pt] {$A$}
                node[right,pos=1.1,scale=.7] {$D$}
            ++(90:1);

        %% m
        \draw[decoration={markings,mark=at position 0.9 with {\arrow{>}},mark=at position .2 with {\arrow{>}}},postaction=decorate]
            ($(coord-2-3)+(30mm,0)$) coordinate (coord-2-5) --
                node[rectangle,pos=.5,draw,fill=white,inner sep=2pt] {$m$}
                node[left,pos=.1,scale=.7,xshift=-2pt] {$B$}
                node[right,pos=1.1,scale=.7] {$E$}
            +(90:1);
        \end{tikzpicture}
    \end{aligned}
\end{equation}
This last line is equivalent via rigidity to $k\otimes l \otimes m$. The computation for the other composition is nearly identical, with $A = \iota P, B=\iota Q$, and is therefore omitted.
We conclude that $\Res$ is a strong monoidal functor.
\end{proof}
\begin{remark}
The oplax part of our proof relies on rigidity, but the lax part holds in more generality.
    The topological-minded reader may view this result as a special case of excision for admissible skeins in the disk as in \cite[Thm. 2.9]{BHskcat}.
\end{remark}

\begin{proposition}\label{propIotaHatOplaxMonoidal}
  The functor $\widehat\iota$ is oplax monoidal, and the canonical map $\widehat\iota (- \otimes -) \to \widehat\iota(-)\otimes \widehat\iota(-)$ is an isomorphism. On the other hand, the map $\widehat\iota(\unit_{\widehat\II}) \to \unit_{\widehat \AA}$ is an isomorphism if and only if $\II=\AA$.
\end{proposition}

\begin{proof}
    The tensor product of $\II$ is inherited from the one on $\AA$, and both tensor products on $\widehat\II$ and $\widehat\AA$ restrict to the standard ones on representable presheaves. This gives exactly the claimed statement on representable presheaves. Both tensor products on $\widehat\II$ and $\widehat\AA$ are then obtained by cocontinuous extensions of these, so the result on representable presheaves implies the general one. 

    On the other hand, $\widehat\iota(\unit_{\widehat\II})(-)$ is a coend
    $$\int^{P\in\II} \Hom(-,P)\otimes \Hom(P,\unit)$$
    and the map $\widehat\iota(\unit_{\widehat\II})(-) \to \Hom_\AA(-,\unit)$ is given by composition applied to summands. If this is an isomorphism, then it remains an isomorphism of vector spaces after plugging in the unit. Hence there exists some object $P\in \II$ and morphisms $i:\unit\to P$ and $\pi: P\to \unit$ which compose to the identity on $\unit$, exhibiting $\unit$ as a retract of $P$. As $\II$ is a tensor ideal, this implies that $\unit \in \II$ and $\II=\AA$.
\end{proof}
Since $\widehat\iota$ preserves the tensor product but not the unit, the object $\widehat\iota(\unit_{\widehat\II}) \in \widehat\AA$ must be an idempotent. 
\begin{proposition}\label{prop:inc-res-inverses}
    We have 
    \begin{equation}\label{eq:inc-res-inverses}
        \Res \circ \widehat\iota \simeq \id_{\widehat\II} \quad \text{and} \quad \widehat\iota \circ \Res \simeq - \otimes \widehat\iota(\unit_{\widehat\II})\ .
    \end{equation}
\end{proposition}
\begin{proof}
The first claim is clear on representable presheaves in $\widehat\II$, as $\widehat\iota(\Hom_\II(-,P)) = \Hom_\AA(-,P)$ and $\Res(\Hom_\AA(-,P)) = \Hom_\II(-,P)$. 

For the second isomorphism, the LHS $\widehat\iota \circ \Res$ is a renormalization functor, meaning it forgets the value of a presheaf $f$ on all but $\II$, then reinduces values on all of $\AA$ in a more standard way. In formulas:
$$\widehat\iota \circ \Res (f) = \int^{P\in\II}\Hom(-,P)\otimes f(P)\ ,$$
while the RHS $-\otimes \widehat\iota(\unit_{\widehat\II})$ by definition is the coend 
\begin{equation}
    f \otimes \widehat\iota(\unit_{\widehat\II}) = \int^{A,B\in\AA,\ Q\in \II} \Hom(-,A\otimes B) \otimes f(A) \otimes \Hom(B,Q)\otimes \Hom(Q,\unit)
\end{equation}
by the co-Yoneda Lemma this reduces to
$$f\otimes \widehat\iota(\unit_{\widehat\II}) \simeq \int^{A\in\AA,\ Q\in \II} \Hom(-,A\otimes Q) \otimes f(A) \otimes \Hom(Q,\unit)$$

The claimed isomorphism is given, for $f = \Hom(-,C)$ by
\begin{equation}
\begin{aligned}
    \int^{P\in\II}\Hom(-,P)\otimes f(P) &\simeq  \int^{A\in\AA,\ Q\in \II} \Hom(-,A\otimes Q) \otimes f(A) \otimes \Hom(Q,\unit)\\
    \begin{tikzpicture}[xscale = 0.5, baseline = 5pt]
    \draw (-1,0) -- (-1,0.5)node[pos = 0.3, left]{\tiny $(-)$}node[pos = 0.3, rotate = 90]{\tiny $\blacktriangleright$} node[rectangle, draw, fill=white]{$m$}-- (-1,1)node[pos = 0.7, left]{\tiny $P$}node[pos = 0.7, rotate = 90]{\tiny $\blacktriangleright$};
    \end{tikzpicture}
    \hskip15pt
    \begin{tikzpicture}[xscale = 0.5, baseline = 5pt]
    \draw (-1,0) -- (-1,0.5)node[pos = 0.3, left]{\tiny $P$}node[pos = 0.3, rotate = 90]{\tiny $\blacktriangleright$} node[rectangle, draw, fill=white]{$n$}-- (-1,1)node[pos = 0.7, left]{\tiny $C$}node[pos = 0.7, rotate = 90]{\tiny $\blacktriangleright$};
    \end{tikzpicture} \quad &\mapsto \quad 
    \begin{tikzpicture}[xscale = 0.5, baseline = 5pt]
    \draw (-3,1) to[out = -90, in = -90, looseness = 1.7] node[midway, above]{\footnotesize $P$}node[midway]{\tiny $\blacktriangleleft$} (-2,1);
    \draw (-1,0) -- (-1,0.5)node[pos = 0.3, left]{\tiny $(-)$}node[pos = 0.3, rotate = 90]{\tiny $\blacktriangleright$} node[rectangle, draw, fill=white]{$m$}-- (-1,1)node[pos = 0.7, left]{\tiny $P$}node[pos = 0.7, rotate = 90]{\tiny $\blacktriangleright$};
    \end{tikzpicture} 
    \hskip15pt 
    \begin{tikzpicture}[xscale = 0.5, baseline = 5pt]
    \draw (-1,0) -- (-1,0.5)node[pos = 0.3, left]{\tiny $P$}node[pos = 0.3, rotate = 90]{\tiny $\blacktriangleright$} node[rectangle, draw, fill=white]{$n$}-- (-1,1)node[pos = 0.7, left]{\tiny $C$}node[pos = 0.7, rotate = 90]{\tiny $\blacktriangleright$};
    \end{tikzpicture}
    \hskip20pt
    \begin{tikzpicture}[xscale = 0.5, baseline = 5pt]
    \draw (0,0) to[out = 90, in = 90, looseness = 1.7] node[midway, above]{\footnotesize $P$}node[midway]{\tiny $\blacktriangleleft$} (1,0);
    \end{tikzpicture}  \  ,\quad  A=P, \ Q = P^*\otimes P \\ 
    \begin{tikzpicture}[xscale = 0.5, baseline = 5pt]
    \draw (-0.2,0.5) -- ++(0,0.5)node[pos = 0.7, left]{\tiny $A$}node[pos = 0.7, rotate = 90]{\tiny $\blacktriangleright$};
    \draw (0.2,0.5) -- ++(0,0.5)node[pos = 0.7, right]{\tiny $Q$}node[pos = 0.7, rotate = 90]{\tiny $\blacktriangleright$};
    \draw (0,0) -- (0,0.5)node[pos = 0.3, left]{\tiny $(-)$}node[pos = 0.3, rotate = 90]{\tiny $\blacktriangleright$} node[rectangle, draw, fill=white]{\footnotesize $k$};
    \end{tikzpicture}
    \hskip15pt
    \begin{tikzpicture}[xscale = 0.5, baseline = 5pt]
    \draw (-1,0) -- (-1,0.5)node[pos = 0.3, left]{\tiny $A$}node[pos = 0.3, rotate = 90]{\tiny $\blacktriangleright$} node[rectangle, draw, fill=white]{\footnotesize $j$}-- (-1,1)node[pos = 0.7, left]{\tiny $C$}node[pos = 0.7, rotate = 90]{\tiny $\blacktriangleright$};
    \draw (0.2,0) -- (0.2,0.5)node[pos = 0.3, left]{\tiny $Q$}node[pos = 0.3, rotate = 90]{\tiny $\blacktriangleright$} node[rectangle, draw, fill=white]{\footnotesize $\ell$};
    \end{tikzpicture}
    ,\quad P = A\otimes Q\ &\mapsfrom\hspace{2cm} k \otimes j \otimes \ell
\end{aligned}
\end{equation}
The two exhibited maps are inverses by the snake property and coend relations.
\end{proof} 

\begin{example}[Continuation of Example \ref{ex:uqiPart1}]\label{ex:uqiPart2}
The restriction functor forgets the value $V$ on the unit object:
    \begin{align*}
            \Res: \widehat\AA &\to \widehat \II&
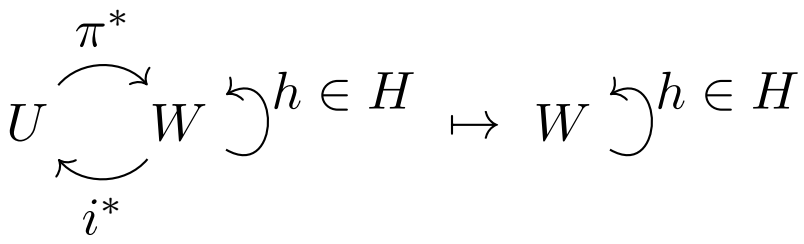
            \begin{tikzpicture}[baseline = -3pt]
            \node (U) at (0,0) {$U$};
            \node (W) at (1,0) {$W$};
            \draw[->] (U) to[out = 50, in = 130, ->] node[pos = 0.5, above]{$\pi^*$} (W);
            \draw[->] (W) to[out = -130, in = -50, ->] node[pos = 0.5, below]{$i^*$} (U);
            \draw[->] (W) to[out = -30, in = 30, looseness=3] node[pos = 0.8, right]{$h\in H$} (W);
            \end{tikzpicture} &\mapsto 
            \begin{tikzpicture}[baseline = -3pt]
            \node (W) at (1,0) {$W$};
            \draw[->] (W) to[out = -30, in = 30, looseness=3] node[pos = 0.8, right]{$h\in H$} (W);
            \end{tikzpicture}
    \end{align*}
and the inclusion functor is computed via colimit, giving
    \begin{align*}
            \widehat\iota: \widehat\II &\to \widehat \AA&
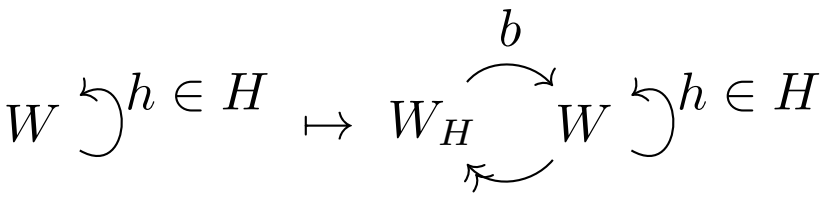
            \begin{tikzpicture}[baseline = -3pt]
            \node (W) at (1,0) {$W$};
            \draw[->] (W) to[out = -30, in = 30, looseness=3] node[pos = 0.8, right]{$h\in H$} (W);
            \end{tikzpicture} &\mapsto 
            \begin{tikzpicture}[baseline = -3pt]
            \node (U) at (0,0) {$W_H$};
            \node (W) at (1,0) {$W$};
            \draw[->] (U) to[out = 50, in = 130, ->] node[pos = 0.5, above]{$b$} (W);
            \draw[->>] (W) to[out = -130, in = -50, ->] node[pos = 0.5, below]{} (U);
            \draw[->] (W) to[out = -30, in = 30, looseness=3] node[pos = 0.8, right]{$h\in H$} (W);
            \end{tikzpicture}            
    \end{align*}
    where  $W_H = W\big/\{ h\cdot w \sim \varepsilon(h)w\}$ is the space of coinvariants.

    The tensor product on $\widehat\II = H{-}\operatorname{mod}$ is the standard one, i.e. with $H$-action given by the coproduct, because this one is cocontinuous and agrees with that on $\II$.
    In contrast, the tensor product on $\widehat\AA$ must be computed using \eqref{eq:presheaf-product}.
    To apply this formula we need to first compute some hom-spaces into tensor products. First, $\Hom_\AA(\unit, \unit \otimes H) \simeq \Cc\langle i \rangle$ and the action of $H^{op} \simeq \End(H)$ by post-composition is given by $h\cdot i = \varepsilon(h)i$. Second, $\Hom_\AA(\unit, H\otimes H) \simeq H$, with $h\in H$ corresponding to the map $[1\mapsto \Delta(b)\cdot (1\otimes h)]$, and $H^{op}\otimes H^{op}$ action given by $(f\otimes g)\cdot h = S(f)hg$. In particular, $\Hom_\AA(\unit, H\otimes H)$ is generated under this post-composition action by a single map corresponding to $1\in H$, and the action has relations $(h_{(1)}\otimes h_{(2)}) \cdot 1 = \varepsilon(h) 1$.

    Given two objects $U\rightleftarrows W$ and $U'\rightleftarrows W'$ of $\widehat\AA$, their tensor product is given explicitly by:    
    
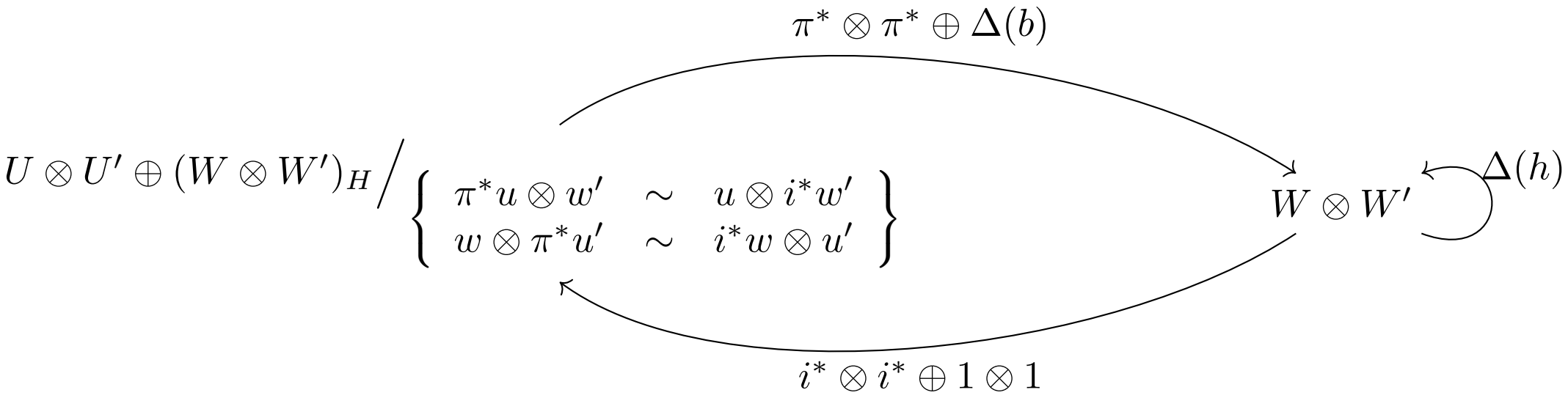
\begin{equation*}
        \begin{tikzpicture}[baseline = -3pt, yscale = 0.5]
            \node (U) at (0,0) {$U\otimes U' \oplus (W \otimes W')_H\Big/_{\left\{ \begin{array}{rcl}
                 % h\cdot w \otimes w' &\sim& w\otimes S(h)\cdot w'  \\
                \pi^*u\otimes w' &\sim & u\otimes i^*w'\\
                w\otimes \pi^* u' &\sim& i^*w\otimes u'
            \end{array}\right\}}$};
            \node (W) at (8,0) {$W\otimes W'$};
            \draw[->] (U) to[out = 50, in = 130, ->] node[pos = 0.5, above]{$\pi^*\otimes \pi^* \oplus \Delta(b)$} (W);
            \draw[->] (W) to[out = -130, in = -50, ->] node[pos = 0.5, below]{$i^*\otimes i^* \oplus 1\otimes 1$} (U);
            \draw[->] (W) to[out = -30, in = 30, looseness=3] node[pos = 0.8, right]{$\Delta(h)$} (W);
            \end{tikzpicture}
    \end{equation*}          
    The idempotent presheaf which has featured prominently in this section is given by
    \begin{equation}
        \widehat\iota(\unit_{\widehat\II}) = 
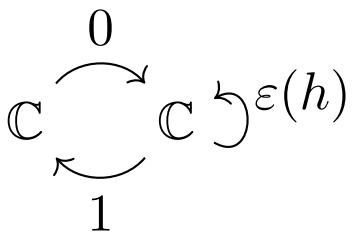
\begin{tikzpicture}[baseline = -3pt]
            \node (U) at (0,0) {$\Cc$};
            \node (W) at (1,0) {$\Cc$};
            \draw[->] (U) to[out = 50, in = 130, ->] node[pos = 0.5, above]{$0$} (W);
            \draw[->] (W) to[out = -130, in = -50, ->] node[pos = 0.5, below]{$1$} (U);
            \draw[->] (W) to[out = -30, in = 30, looseness=3] node[pos = 0.8, right]{$\varepsilon(h)$} (W);
            \end{tikzpicture}
    \end{equation} 
    The canonical map $\widehat\iota(\unit_{\widehat\II}) \to \unit$ is zero on the first component and $1\mapsto 1$ on the second. In general, the canonical map $\widehat\iota \Res \left( U\rightleftarrows W \right) \to \left( U\rightleftarrows W \right)$ is given by the identity on the $W$-component and by $i^*:W_H\to U$ on the $U$-component.

    There is a unique (up to scalar) morphism $\eta: \unit \to \widehat\iota(\unit_{\widehat\II})$ which is $1\mapsto 1$ on the first component and $0$ on the second. 
\end{example}

\subsection{Internal skein algebras}\label{sec:comparing-internal}
The main result of this section is:
\begin{theorem}\label{thm:compareIIandAAinternalskeins}
    The $\AA$-internal skein algebra maps to the $\II$-skein algebra under the restriction functor, i.e. we have an algebra isomorphism in $\widehat\II$:
    $$\Res(\Sk_\AA^{int}(\Sigma)) \simeq \Sk_\II^{int}(\Sigma)\ .$$
    
\end{theorem}

The key observation for this result is the following.
\begin{lemma}\label{lem:Iskein=Askeinwithadmboundary}
    Let $M$ be a connected 3-manifold with non-empty boundary and $X$ a non-empty set of $\II$-coloured framed points in $\partial M$, with at least one point in each connected component of $M$ (though not necessarily each connected component of $\partial M$.)
    The inclusion of admissible skeins into all skeins
    $$\Sk_\II(M;X) \to \Sk_\AA(M;X)$$
    is an isomorphism of vector spaces.
\end{lemma}
\begin{proof}
    This map is surjective because any $\AA$-skein with boundary $X$ must have at least one strand ending at a boundary point in $X$ and therefore must be coloured by an object of $\II$. It is therefore admissible.
    It is injective because any $\AA$-skein relation in a ball must have some $\II$ coloured strand lying outside the cube (again, the strands ending at $X$) hence be an admissible skein relation.
\end{proof}
\begin{remark}
    This result needs the presence of an $\II$-coloured point in the boundary. In general, the inclusion of admissible skeins in all skeins in neither injective nor surjective.
\end{remark}

\begin{lemma}\label{lemma:full-inclusion-for-FH}
    Let $\II \subseteq \AA$ be a tensor ideal in a ribbon category, in particular a full inclusion, then for every surface $\Sigma$ there is an induced full inclusion on factorization homology 
    $$\int_\Sigma\widehat\II \inj \int_\Sigma\widehat\AA\ . $$
    This map is natural with respect to embeddings $\Sigma\inj\Sigma'$ which are surjective on connected components.
\end{lemma}
\begin{proof}
    It is shown in \cite{BHskcat} (and before in \cite{CookeExcision} for $\widehat\AA$) that factorization homology is described by skein categories. Then this functor maps an admissible $\II$-labelling $X\subseteq \Sigma$ to itself seen as an $\AA$-labelling, and on morphisms is given by the inclusion
    $$\Sk_\II(\Sigma\times [0,1]; X,Y) \to \Sk_\AA(\Sigma\times [0,1]; X,Y)$$
    which is indeed an isomorphism by Lemma \ref{lem:Iskein=Askeinwithadmboundary}. So $\SkCat_\II(\Sigma) \to \SkCat_\AA(\Sigma)$ is a full inclusion, and the map between presheaf categories is too.
\end{proof}
Together, Lemmas \ref{lem:Iskein=Askeinwithadmboundary},\ref{lemma:full-inclusion-for-FH} imply that restriction respects distinguished presheaves. This is notable because skein algebras and their modified cousins are both defined as endomorphisms of distinguished objects.
\begin{corollary}
    The distinguished object $\Dist_\Sigma^\AA \in \int_\Sigma\widehat\AA$ maps to the distinguished object $\Dist_\Sigma^\II \in \int_\Sigma\widehat\II $ under the restriction of preseheaves, i.e.
    $$\Res(\Dist_\Sigma^\AA) \simeq \Dist_\Sigma^\II\ .$$
\end{corollary}
\begin{proof}
    The distinguished object in the $\AA$-skein category is represented by the empty labelling. The distinguished object in the $\II$-skein category is identified in \cite{BHskcat} as the presheaf $$X \mapsto \Sk_\II(\Sigma\times [0,1]; X,\emptyset)$$
    which is the restriction of $\Dist_\Sigma^\AA$ by Lemma \ref{lem:Iskein=Askeinwithadmboundary}.
\end{proof}
We now have all we need to prove Theorem \ref{thm:compareIIandAAinternalskeins}.
\begin{proof}[Proof of Theorem \ref{thm:compareIIandAAinternalskeins}]
Using the coend description of both internal skein algebras, we obtain
\begin{multline*}
    \Res(\Sk_\AA^{int}(\Sigma)) \simeq \Res\left( \int^{X\in\AA} X \otimes \Sk_\AA(\Sigma\times I; X,\emptyset)\right) \simeq \int^{X\in\II} X \otimes \Sk_\AA(\Sigma\times I; X,\emptyset) \\
    \overset{\tiny \text{Lem. }\ref{lem:Iskein=Askeinwithadmboundary}}\simeq \int^{X\in\II} X \otimes \Sk_\II(\Sigma\times I; X,\emptyset) \simeq \Sk_\II^{int}(\Sigma)\ .
\end{multline*}
Moreover, the isomorphism of Lemma \ref{lem:Iskein=Askeinwithadmboundary}, which is simply the inclusion of skeins, respects the product. 
\end{proof}

\subsection{Admissible skein modules as a renormalization of non-admissible ones}
Admissible skein modules, like modified skein modules, were introduced as an adaptation of skein theory to non-semisimple settings. We show here how this well established construction naturally arises in the categorical framework developed in \cite{BHskcat} and the current work.

First we must extend the definition of \emph{admissible skein modules} \cite{CGPAdmissbleskein} in a straightforward way, to include boundary conditions in $\AA$.
\begin{definition}[\it relative admissible skein module]
    Let $M$ be a compact oriented 3-manifold and $X$ an $\AA$-labelling of its boundary. The \emph{relative admissible skein module} of $M$ with boundary label $X$ is the vector space $\Sk_\II(M;X)$ generated by $\AA$-coloured ribbon graphs in $M$ with boundary $X$ which are admissible (in the sense that they have at least one $\II$-coloured edge per connected component) modulo isotopy and skein relations which are admissible (in the sense that there is at least one $\II$-coloured edge outside of the cube where the relation happens). 
\end{definition}
On the other hand, the $\II$-internal skein module 
$\Sk_\II^{int}(M)(P) = \Sk_\II(M;P) \overset{\ref{lem:Iskein=Askeinwithadmboundary}}{\simeq} \Sk_\AA(M;P)$ is built of skein module without admissibility conditions, and the cocontinuous extension $\widehat\iota: \widehat\II \to \widehat\AA$ gives a canonical way to extend it to have values on $\AA$. This procedure recreates admissibility conditions in a canonical way:
\begin{proposition} \label{prop:compareIntSk3mflds}
    There are natural isomorphisms
        $$\Res(\Sk_\AA^{int}(M))(P) \simeq \Sk_\II^{int}(M)(P)$$
for $P\in \II$, and
    $$\widehat\iota\Res(\Sk_\AA^{int}(M))(A) \simeq \Sk_\II(M;A)$$
    for $A\in\AA$.
\end{proposition}
\begin{proof}
The first claim follows by the same proof as Theorem \ref{thm:compareIIandAAinternalskeins}.

For the second, we note that excision of relative admissible skein modules with boundary labels in $\AA$ instead of $\II$ follows by the exact same proof as \cite[Prop. 2.22]{BHskcat}. We use this to cut $M$ along a disk which separates a little ball containing the boundary label from the rest of the manifold. We obtain:
    \begin{equation}
    \Sk_\II(M;A) \simeq \int^{P\in\II} \hskip-15pt \Sk_\II(D^2\times I; A,P) \otimes \Sk_\II(M;P) \simeq \int^{P\in\II}\hskip-15pt \Hom_\AA(A,P) \otimes \Hom_{\widehat\II}(P,\Sk_\II^{int}(M))
    \end{equation}
    which is exactly the formula computing the cocontinuous extension $\widehat\iota(\Sk_\II^{int}(M))(A)$ from \eqref{eq:extension-to-presheaves}.
\end{proof}

Setting $M = B^3$ and noticing that $\Res(\Sk_\AA^{int}(B^3)) \simeq \Hom_\AA(-,\unit) = \unit_{\widehat\II}$, we get the following corollary of Proposition \ref{prop:compareIntSk3mflds}:
\begin{corollary}
    There is an isomorphism of presheaves 
    $$\widehat\iota(\unit_{\widehat\II})(-) \simeq \Sk_\II(B^3;-)$$
    between the renormalization of the unit and admissible skeins in the ball with boundary. 
\end{corollary}
This in turn produces a link with modified traces:
\begin{corollary}\label{cor:iotahatof1isskeinsinB3}
    If $\AA$ is a unimodular tensor category in the sense of \cite{EGNO} and $\II$ is the ideal of projective objects, then $\widehat\iota(\unit_{\widehat\II})(\unit)$ is one-dimensional, and choosing an isomorphism with $\Bbbk$ amounts to choosing a modified trace on $\II$.
\end{corollary}
\begin{proof}
    The admissible skein module of the 3-ball without boundary labels is dual to the space of modified traces \cite{CGPAdmissbleskein}, which is one-dimensional under our hypotheses \cite{GKPmtrace}.

    Note however that, by Proposition \ref{propIotaHatOplaxMonoidal}, the canonical map $\widehat\iota(\unit_{\widehat\II})(\unit) \to \End(\unit)=\Bbbk$ is zero unless $\AA$ is semisimple.
\end{proof}
\begin{remark}
    For the case of finite tensor categories, Corollary \ref{cor:iotahatof1isskeinsinB3} has a more algebraic proof using calculations in the spirit of \cite{FuchsSchaumannSchweigertBimoduleRadfordS4}. The existence of a non-degenerate modified trace provides an isomorphism $\Hom_\AA(P, A)\simeq \Hom_\AA(A,P)^*$ for $P\in\II$ and $A\in \AA$. We obtain
    \begin{multline}
        \widehat\iota(\unit_{\widehat\II})(A) := \int^{P\in\II} \Hom_\AA(A,P)\otimes \Hom_\AA(P,\unit) \simeq \int^{P\in\II} \Hom_\AA(P,A)^*\otimes \Hom_\AA(P,\unit) \\ \simeq \int^{P\in\II}\Hom_\AA\left(P\otimes \Hom_\AA(P,\unit), A\right)^* \simeq \Hom_\AA\left(\int^{P\in\II}P\otimes \Hom_\AA(P,\unit), A\right)^*  \\
        \simeq\Hom_\AA(\unit,A)^*
    \end{multline}
    because the functor $\Hom_\AA(-,A)^*:\AA\to \Vect$, unlike $\Hom_\AA(A,-)$, is right exact.
\end{remark}

\subsection{Comparing the three skein algebras}\label{sec:comparing-skalg}
We consider three standard (non-internal) skein algebras associated to $\Sigma$ and $\II \subseteq \AA$:
\begin{description}
    \item[The $\AA$-skein algebra $\SkAlg_\AA(\Sigma)$] is the algebra of $\AA$-labelled skeins in $\Sigma\times I$. If $\Sigma$ has boundary, then it relates to the internal skein algebra as 
\begin{equation}
    \SkAlg_\AA(\Sigma) \simeq \Hom_{\widehat\AA}(\unit_{\widehat\AA},\Sk_\AA^{int}(\Sigma))
\end{equation}

\item[The $\II$-skein algebra $\SkAlg_\II(\Sigma)$,] or modified skein algebra, is the endomorphism algebra of the distinguished presheaf in the $\II$-skein category. If $\Sigma$ has boundary, it is described by bicoloured graphs \cite{BHskcat}, and relates to the internal skein algebra as
\begin{equation}
    \SkAlg_\II(\Sigma) \simeq \Hom_{\widehat\II}(\unit_{\widehat\II},\Sk_\II^{int}(\Sigma))\simeq \Hom_{\widehat\AA}(\widehat\iota(\unit_{\widehat\II}),\Sk_\AA^{int}(\Sigma)\otimes \widehat\iota(\unit_{\widehat\II}))
\end{equation}
where the second isomorphism follows from the fact that $\widehat\iota$ is fully faithful, Theorem \ref{thm:compareIIandAAinternalskeins} and Proposition \ref{prop:inc-res-inverses}.

\item[The admissible $\II$-skein algebra $\SkAlg^{adm}_\II(\Sigma)$] is a non-unital algebra of admissible skeins in $\Sigma\times I$ defined in \cite{CGPAdmissbleskein}. If $\Sigma$ has boundary it relates to the internal skein algebra as
\begin{equation}
        \SkAlg^{adm}_\II(\Sigma) \simeq \Hom_{\widehat\AA}(\unit_{\widehat\AA},\Sk_\AA^{int}(\Sigma)\otimes \widehat\iota(\unit_{\widehat\II}))
\end{equation}
by applying Proposition \ref{prop:compareIntSk3mflds} on $M=\Sigma\times I$.
\end{description}

These three skein algebras come with comparison maps
\begin{equation}\label{eq:triangleComparisonSkeinalg}
    \begin{tikzpicture}[xscale = 1.5, baseline = 10pt]
        \node (A) at (0,1) {$\SkAlg_\AA(\Sigma)$};
        \node (I) at (2,1) {$\SkAlg_\II(\Sigma)$};
        \node (Adm) at (1,0) {$\SkAlg_\II^{adm}(\Sigma)$};
        \draw[->] (A) -- (I) node[midway, above]{\small $\Res_*$};
        \draw[->] (Adm) -- (A) node[midway, below left]{\small $\iota_*$};
        \draw[->] (I) -- (Adm) node[midway, below right=-2pt]{\small $\Gamma_0^*$};
    \end{tikzpicture}
\end{equation}
where the map $\Gamma_0^*$ depends on the choice of an element $\Gamma_0\in \Sk_\II(B^3)\simeq \Hom_{\widehat\AA}(\unit, \widehat\iota(\unit_{\widehat\II}))$ called a tendril (the name is borrowed from Reutter--Walker). This vector space is 1-dimensional in many examples, in which case the kernel and cokernel of $\Gamma_0^*$ are independent of the choice of tendril.

These comparison maps are defined as follows. 

\begin{description}
    \item[The inclusion map $\iota_*: \SkAlg^{adm}_\II(\Sigma) \to \SkAlg_\AA(\Sigma)$] maps an admissible skein $T \in \SkAlg^{adm}_\II(\Sigma)$ to the same skein $T\in \SkAlg_\AA(\Sigma)$, forgetting that it is admissible. It is a map of non-unital algebras. When $\Sigma$ has boundary, it can be described in the algebraic framework above as the map 
    \begin{equation}
\begin{aligned}
\Hom_{\widehat\AA}(\unit_{\widehat\AA},\Sk_\AA^{int}(\Sigma)\otimes \widehat\iota(\unit_{\widehat\II})) & \to 
\Hom_{\widehat\AA}(\unit_{\widehat\AA},\Sk_\AA^{int}(\Sigma))\\
f &\mapsto (\id_{\Sk_\AA^{int}(\Sigma)}\otimes c)\circ f
\end{aligned}
\end{equation}
where $c : \widehat\iota(\unit_{\widehat\II})\to\unit_{\widehat{A}}$ is the canonical map associated to the oplax monoidal structure in Proposition~\ref{propIotaHatOplaxMonoidal}.

\item[The restriction map $\Res_*: \SkAlg_\AA(\Sigma) \to \SkAlg_\II(\Sigma)$] is the algebra map described in \cite[Def. 2.13]{BHskcat} which lets an $\AA$-skein act on admissible skeins by stacking. When $\Sigma$ has boundary, it can be described in the algebraic framework above as applying the functor $\Res$:
\begin{equation}
    \Hom_{\widehat\AA}(\unit_{\widehat\AA},\Sk_\AA^{int}(\Sigma)) \overset{\Res}{\to} \Hom_{\widehat\II}(\Res(\unit_{\widehat\AA}),\Res(\Sk_\AA^{int}(\Sigma))) \overset{\ref{prop:Res1istheunitofIIhat},\ref{thm:compareIIandAAinternalskeins}}\simeq \Hom_{\widehat\II}(\unit_{\widehat\II},\Sk_\II^{int}(\Sigma))
\end{equation}
Equivalently, by Proposition \ref{prop:inc-res-inverses}, it is given by 
    \begin{equation}
\begin{aligned}
\Hom_{\widehat\AA}(\unit_{\widehat\AA},\Sk_\AA^{int}(\Sigma))& \to 
\Hom_{\widehat\AA}(\widehat\iota(\unit_{\widehat\II}),\Sk_\AA^{int}(\Sigma)\otimes \widehat\iota(\unit_{\widehat\II}))
\\
f &\mapsto f \otimes \id_{\widehat\iota(\unit_{\widehat\II})}
\end{aligned}
\end{equation}

\item[The action on the tendril $\Gamma_0^*: \SkAlg_\II(\Sigma) \to \SkAlg_\II^{adm}(\Sigma)$] depends on a choice of a ``tendril" $\Gamma_0\in \Sk^{adm}_\II(B^3)$ and is induced by the embedding the tendril in $\Sigma \times I$ and letting the modified skein algebra act on it, with the action of \cite[Def. 2.24]{BHskcat}. When $\Sigma$ has boundary, it can be described in the algebraic framework above as:
    \begin{equation}
\begin{aligned}
\Hom_{\widehat\AA}(\widehat\iota(\unit_{\widehat\II}),\Sk_\AA^{int}(\Sigma)\otimes \widehat\iota(\unit_{\widehat\II}))& \to 
\Hom_{\widehat\AA}(\unit_{\widehat\AA},\Sk_\AA^{int}(\Sigma)\otimes \widehat\iota(\unit_{\widehat\II}))
\\
f &\mapsto f \circ \eta
\end{aligned}
\end{equation}
where $\eta \in \Hom_{\widehat\AA}(\unit, \widehat\iota(\unit_{\widehat\II}))$ is the element associated with $\Gamma_0$ under the isomorphism of Corollary \ref{cor:iotahatof1isskeinsinB3}.
\end{description}

 For $\Sigma = \Dd^2$ the disk and $\II=\Proj\subseteq\AA$ unimodular, a choice of modified trace on $\II$ prescribes an element $\Gamma_0 \in \Sk^{adm}_\II(\Sigma)$, and triangle \eqref{eq:triangleComparisonSkeinalg} is isomorphic to 
\begin{equation}
    \begin{tikzpicture}[xscale = 1.5, baseline = 10pt]
        \node (A) at (0,1) {$\SkAlg_\AA(\Dd^2)$};
        \node (I) at (2,1) {$\SkAlg_\II(\Dd^2)$};
        \node (Adm) at (1,0) {$\SkAlg_\II^{adm}(\Dd^2)$};
        \draw[->] (A) -- (I) node[midway, above]{\small $\Res_*$};
        \draw[->] (Adm) -- (A) node[midway, below left]{\small $\iota_*$};
        \draw[->] (I) -- (Adm) node[midway, below right=-2pt]{\small $\Gamma_0^*$};
    \end{tikzpicture}
\quad \simeq\quad
\begin{tikzpicture}[xscale = 1.5, baseline = 10pt]
        \node (A) at (0,1) {$\Cc$};
        \node (I) at (2,1) {$\Cc$};
        \node (Adm) at (1,0) {$\Cc$};
        \draw[->] (A) -- (I) node[midway, above]{\small $1$};
        \draw[->] (Adm) -- (A) node[midway, below left]{\small $0$};
        \draw[->] (I) -- (Adm) node[midway, below right=-2pt]{\small $1$};
    \end{tikzpicture}
\end{equation}

 \begin{example}[Continuation of Examples \ref{ex:uqiPart1} and \ref{ex:uqiPart2}]\label{ex:uqiPart3} Using these algebraic descriptions, we can compute explicitly all three type of skein algebras for $\Sigma=Ann$ the annulus in the example of $u_{\sqrt{-1}}(\mathfrak{sl}_2)$:

 \begin{theorem}\label{thm:triangleforuisl2atAnn}
 The triangle \eqref{eq:triangleComparisonSkeinalg} in the case $\Sigma = Ann$ and $\II \subseteq\AA$ of Example \ref{ex:uqiPart1} is isomorphic to 
     
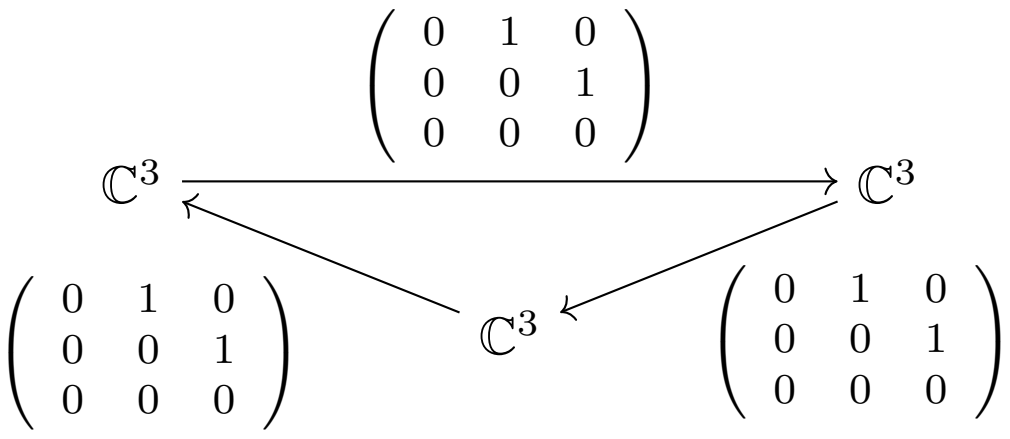
\begin{equation}
    \begin{tikzpicture}[xscale = 2.5, baseline = 10pt]
        \node (A) at (0,1) {$\Cc^3$};
        \node (I) at (2,1) {$\Cc^3$};
        \node (Adm) at (1,0) {$\Cc^3$};
        \draw[->] (A) -- (I) node[midway, above]{\footnotesize $\left(\begin{array}{ccc}
            0&1 &0  \\
             0&0&1\\
             0&0&0
        \end{array}\right)$};
        \draw[->] (Adm) -- (A) node[midway, below left]{\footnotesize $\left(\begin{array}{ccc}
            0&1 &0  \\
             0&0&1\\
             0&0&0
        \end{array}\right)$};
        \draw[->] (I) -- (Adm) node[midway, below right=-2pt]{\footnotesize $\left(\begin{array}{ccc}
            0&1 &0  \\
             0&0&1\\
             0&0&0
        \end{array}\right)$};
    \end{tikzpicture}
\end{equation}
 \end{theorem}
These computations will occupy the rest of this section. 
 The canonical coend for $\II$, $$\LL_\II = \int^{P\in \II} P^*\otimes P \in \widehat\II\ ,$$
can be computed explicitly, using that $\II$ is generated by $H$ and that $\End(H) = H^{op}$:
 \begin{equation}
     \LL_\II = H^*\otimes H\big/ \{\varphi\otimes gh \sim \varphi(-\cdot h) \otimes g \mid  \varphi\in H^*, g \in H, h\in H^{op} \} \simeq H^*
 \end{equation}
 The $H$ action on $\LL_\II$ is given by $h\cdot \varphi  = \varphi(S(h_{(1)})\cdot -\cdot h_{(2)})$, namely $\LL_\II$ is the coadjoint representation.
It splits as a direct sum with 5 summands:
 \begin{equation*}
     \LL_\II = 
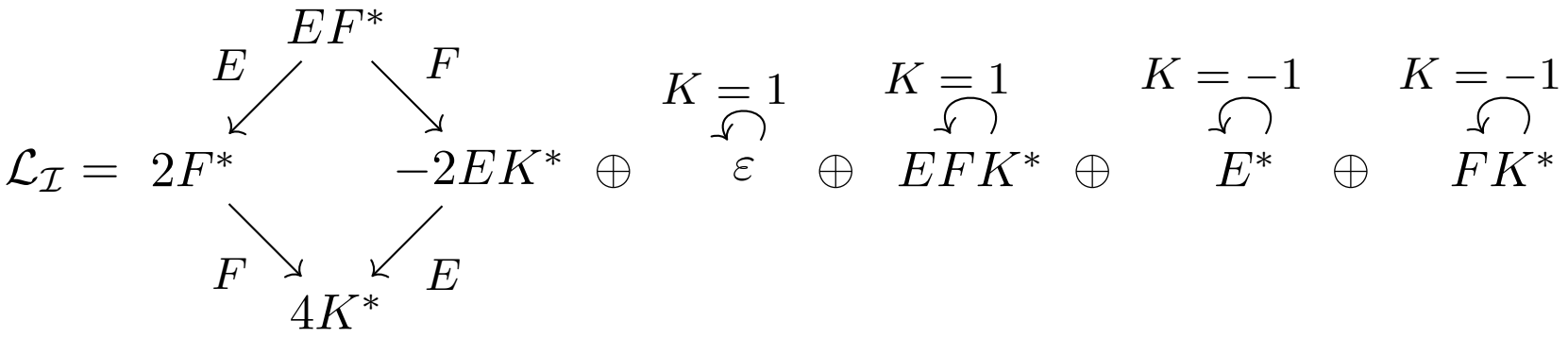
\begin{tikzpicture}[baseline = -3pt]
         \node (EF) at (1,1) {$EF^*$};
         \node (F) at (0,0) {$2F^*$};
         \node (EK) at (2,0) {$-2EK^*$};
         \node (K) at (1,-1) {$4K^*$};
         \draw[->] (EF)--(F)node[midway, above left]{\small $E$};
         \draw[->] (EF)--(EK)node[midway, above right]{\small $F$};
         \draw[->] (F)--(K)node[midway, below left]{\small $F$};
         \draw[->] (EK)--(K)node[midway, below right]{\small $E$};
     \end{tikzpicture}
     \oplus \begin{tikzpicture}[baseline = -3pt]
         \node (N) at (0,0) {$\varepsilon$};
         \draw[->] (N) to[out = 60, in = 120, looseness=3.5] node[pos = 0.8, above]{\small $K = 1$} (N);
     \end{tikzpicture}
     \oplus \begin{tikzpicture}[baseline = -3pt]
         \node (N) at (0,0) {$EFK^*$};
         \draw[->] (N) to[out = 60, in = 120, looseness=3.5] node[pos = 0.8, above]{\small $K = 1$} (N);
     \end{tikzpicture}
     \oplus \begin{tikzpicture}[baseline = -3pt]
         \node (N) at (0,0) {$E^*$};
         \draw[->] (N) to[out = 60, in = 120, looseness=3.5] node[pos = 0.8, above]{\small $K = -1$} (N);
     \end{tikzpicture}
     \oplus \begin{tikzpicture}[baseline = -3pt]
         \node (N) at (0,0) {$FK^*$};
         \draw[->] (N) to[out = 60, in = 120, looseness=3.5] node[pos = 0.8, above]{\small $K = -1$} (N);
     \end{tikzpicture}
 \end{equation*}
 where  $H^*$ is equipped with the basis dual to $1,K,E,EK,F,FK,EF,EFK$, and $\varepsilon = 1^* + K^*$ is the counit.

 This is enough to compute the $\II$-skein algebra, which is given by $H$-invariants in $\LL_\II$:
 \begin{equation}
     \SkAlg_\II(Ann)\simeq \Hom_{\widehat\II}(\unit_{\widehat\II}, \LL_\II) = (H^*)^H = \langle K^*, \varepsilon, EFK^*\rangle\  . 
 \end{equation}
Note that the second vector $EFK^*$ is Lyubashenko's non-semisimple Kirby colour, the integral in $\LL_\II$. We will observe below that it is not in the image of the map $\SkAlg_\AA(Ann) \to \SkAlg_\II(Ann)$.

The image of the coadjoint representation under the inclusion functor is 
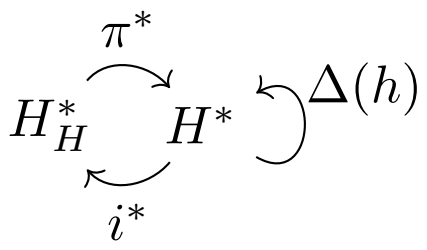
\begin{equation}
    \widehat\iota (\LL_\II) = \begin{tikzpicture}[baseline = -3pt]
            \node (U) at (0,0) {$H^*_H$};
            \node (W) at (1,0) {$H^*$};
            \draw[->] (U) to[out = 50, in = 130, ->] node[pos = 0.5, above]{$\pi^*$} (W);
            \draw[->] (W) to[out = -130, in = -50, ->] node[pos = 0.5, below]{$i^*$} (U);
            \draw[->] (W) to[out = -30, in = 30, looseness=3] node[pos = 0.8, right]{$\Delta(h)$} (W);
            \end{tikzpicture}
\end{equation}
which allows us to compute the admissible skein algebra as the coinvariants of $\LL_\II$:
\begin{equation}
         \SkAlg_\II^{adm}(Ann)\simeq \Hom_{\widehat\AA}(\unit, \widehat\iota(\LL_\II)) = (H^*)_H = \langle \varepsilon,EFK^*,  EF^*\rangle\  . 
\end{equation}

The canonical coend for $\AA$ requires a bit more work. It is generated by two components: $$
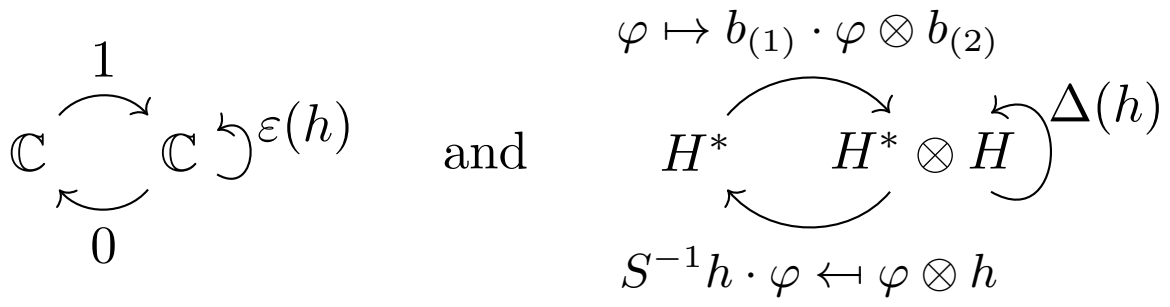
\begin{tikzpicture}[baseline = -3pt]
            \node (U) at (0,0) {$\Cc$};
            \node (W) at (1,0) {$\Cc$};
            \draw[->] (U) to[out = 50, in = 130, ->] node[pos = 0.5, above]{$1$} (W);
            \draw[->] (W) to[out = -130, in = -50, ->] node[pos = 0.5, below]{$0$} (U);
            \draw[->] (W) to[out = -30, in = 30, looseness=3] node[pos = 0.8, right]{$\varepsilon(h)$} (W);
            \end{tikzpicture}\quad \text{ and } \quad \begin{tikzpicture}[baseline = -3pt]
            \node (U) at (0,0) {$H^*$};
            \node (W) at (1.5,0) {$H^*\otimes H$};
            \draw[->] (U) to[out = 50, in = 130, ->] node[pos = 0.5, above]{\small $\varphi \mapsto b_{(1)}\cdot\varphi \otimes b_{(2)}$} (W);
            \draw[->] (W) to[out = -130, in = -50, ->] node[pos = 0.5, below]{\small $S^{-1}h\cdot\varphi \mapsfrom \varphi\otimes h$} (U);
            \draw[->] (W) to[out = -30, in = 30, looseness=3] node[pos = 0.8, right]{$\Delta(h)$} (W);
            \end{tikzpicture}$$
 \end{example}
 where we used $H^* \simeq (H^*\otimes H)_H$ given by $\varphi \mapsto \varphi\otimes 1$ and $S^{-1}h\cdot\varphi \mapsfrom \varphi\otimes h$.

 The second component is quotiented by a relation for every $h\in H$, and the first and second components are glued together by both a $\pi$ and an $i$-relation. We obtain:
     
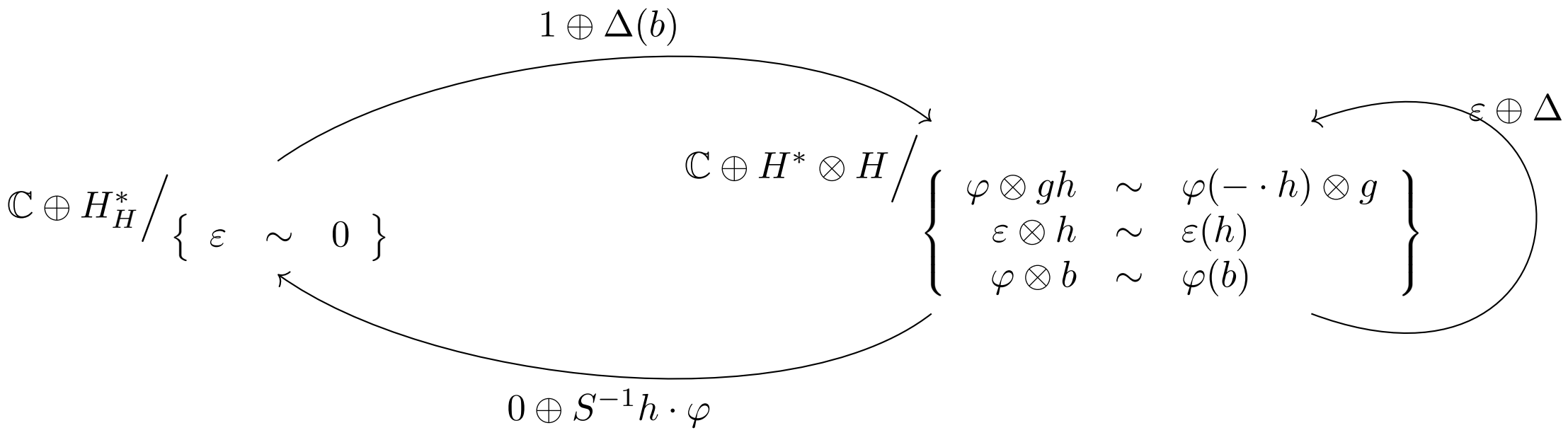
\begin{equation*}
        \begin{tikzpicture}[baseline = -3pt, yscale = 0.5]
            \node (U) at (0,0) {$\Cc \oplus H^*_H\Big/_{\left\{ \begin{array}{rcl}
                % \varphi(h\cdot -) &\sim& \varphi(-\cdot h)\\
                \varepsilon &\sim & 0\\
                % 0 &\sim& \varepsilon
            \end{array}\right\}}$};
            \node (W) at (8,0) {$\Cc \oplus H^*\otimes H\Big/_{\left\{ \begin{array}{rcl}
                \varphi\otimes gh &\sim& \varphi(-\cdot h) \otimes g \\
                \varepsilon\otimes h &\sim & \varepsilon(h)\\
                \varphi\otimes b &\sim& \varphi(b)
            \end{array}\right\}}$};
            \draw[->] (U) to[out = 50, in = 130, ->] node[pos = 0.5, above]{$1 \oplus \Delta(b)$} (W);
            \draw[->] (W) to[out = -130, in = -50, ->] node[pos = 0.5, below]{$0 \oplus S^{-1}h\cdot\varphi$} (U);
            \draw[->] (W) to[out = -30, in = 30, looseness=3] node[pos = 0.8, right]{$\varepsilon\oplus \Delta$} (W);
            \end{tikzpicture}
    \end{equation*}   
Here the right-hand term is a recomputation of $\LL_\II$, whereas the left-hand one is computing the $\AA$-skein algebra:
 \begin{equation}
         \SkAlg_\AA(Ann)\simeq \Hom_{\widehat\AA}(\unit, \LL_\AA) = (H^*)_H/\varepsilon \oplus \Cc = \langle EFK^*, EF^*\rangle\oplus \Cc \ . 
\end{equation}

The inclusion map $\iota_*: \SkAlg^{adm}_\II(Ann) \simeq H^*_H \to \SkAlg_\AA(Ann)\simeq H^*_H\big/\varepsilon \oplus \Cc$ is the canonical quotient map on the first summand.
The restriction map $\Res_*: \SkAlg_\AA(\Sigma)\simeq H^*_H\big/\varepsilon \oplus \Cc \to \SkAlg_\II(\Sigma)\simeq (H^*)^H$ is multiplication by $b:H^*_H\to (H^*)^H$ on the first summand, hence $EF^*\mapsto 4K^*$ and $EFK^*\mapsto 0$, and maps $1\in \Cc$ to $\varepsilon$.
The action on the tendril $\Gamma_0^*: \SkAlg_\II(\Sigma) \to \SkAlg_\II^{adm}(\Sigma)$ is the canonical map $(H^*)^H \to H^*_H$.

Note that we could have chosen a bigger category $\AA\subseteq H{-}\operatorname{mod}$ containing $\II$ and the unit, which would change the dimension of $\SkAlg_\AA(Ann)$. For example, for $\AA$ generated by $H,\unit$ and the invertible module $\Cc_-$ where $K$ acts as $-1$, it is 4-dimensional.

\section{Applications to stated skein algebras}\label{sec:statedskein}
Stated skein algebras were introduced for $\mathrm{SL}_2$ in \cite{LeStated} then later generalized to $\mathrm{SL}_n$ in \cite{LeSikoraStatedSLn}.
The following general definition was announced by Costantino--Korinman--L\^e and can be found in \cite[Def. 6.5]{CostantinoFaitgStatedSkein}:
\begin{definition}[\it stated skein algebra]\label{def:statedskeinalgebra}
If $\AA \subseteq \mathcal O{-}\comod^{fd}$ is a ribbon subcategory of a category of of comodules over a coribbon Hopf algebra, the \textit{stated skein algebra} $\mathcal{S}_\AA(\Sigma) \in  \mathcal O{-}\comod$ of a surface $\Sigma$ equipped with a red interval as above is the vector space spanned by stated tangles as in Example \ref{ex:statedskeindescription} but with any boundary label $X\in\AA$, modulo the same boundary skein relations. It is equipped with an $\mathcal O$ comodule structure induced by the coaction on the states.

In other words, it is the coend 
\begin{equation}
    \mathcal{S}_\AA(\Sigma) = \int^{X\in \AA} j(X) \otimes \Sk_\AA(\Sigma\times I; X,\emptyset) \in \mathcal O{-}\comod
\end{equation}
where $j: \AA \to \mathcal O{-}\comod$ is the inclusion into all comodules. 
\end{definition}

One particularly interesting class of examples comes from quantum groups at a root of unity. There are many different versions of these - we consider Lusztig's divided power quantum group, which yields braided and balanced categories and who's skein theory recovers the Kauffman bracket for $SL_2$. 
\begin{definition}[\it $\mathrm{Rep}_qG$ for $q$ a root of unity]
    Let $G$ be a reductive complex algebraic group and $q\in \mathbb C^\times$ a primitive $r$-th root of unity. Let $Rep_q G$ be the braided balanced presentable category of locally-finite type-1 modules over Lusztig's divided power quantum group $\mathcal{U}_q^L(\mathfrak{g})$. 
\end{definition}
We can equivalently describe $\mathrm{Rep}_qG$ as the category of all $\mathcal{O}_q(G)$-comodules \cite{LusztigQGrprootof1}.
    In either case, this category is cp-rigid in the sense of \cite{BJS}.
    
    We will be particularly interested in the full subcategory $\AA$ of tilting modules and its tensor ideal $\II$ of finite-dimensional projective modules. Indeed, it is well-known that $Rep_qG$ has enough compact-projectives, i.e. $Rep_qG\simeq\widehat\II$, and that the projective modules are tilting, i.e. $\II\subseteq \AA$, see \cite[Thm. 9.12]{AndersenPoloWenRepQA}. 
\begin{example}
In the case $G=SL_2$, the category of tilting modules is the Karoubi completion of the Temperley--Lieb category 
$$\AA \simeq Kar(TL)$$
see e.g. \cite[Prop. 2.3]{AndersenStroppelTubbenhauerSsHecke}.  We equip it with the usual ribbon structure of $TL$, noting that this agrees with the usual ribbon structure of $Rep_qSL_2$ only up to a sign \cite{Tingley}.
In particular, $\AA$-skein modules and algebras correspond to Kauffman bracket skein modules and algebras. 
It is shown in \cite[Section 3]{HaiounStated} that the boundary skein relations in stated skein algebras \cite[Eq. (12-13)]{LeStated} match precisely the boundary skein relations \eqref{eq:boundary_skein_relation}, and that L\^e's definition of stated skein algebras do match Definition \ref{def:statedskeinalgebra} for $SL_2$.
\end{example}

Next, suppose that $\mathcal{O}$ is a coribbon Hopf algebra, that its category of finite dimensional comodules have enough projectives $\II$, and that $\AA$ is a ribbon subcategory of finite dimensional comodules containing all the projectives $\II$.

It is very interesting to note at this point that, even though there is no admissibility conditions in Definition \ref{def:statedskeinalgebra}, it provides an $\mathcal{O}$-comodule, namely
$$\SS_\AA(\Sigma) \in \widehat\II$$
when one might have expected that $\SS_\AA(\Sigma) \in \widehat\AA$ since there is never mention of projective objects. 

\begin{theorem}\label{thm:statedinternalskein} Given $\II\subseteq \AA \subseteq \mathcal O{-}\comod^{fd}$ as above, there is an isomorphism of algebras in $\widehat\II$
    $$\SS_\AA(\Sigma) \simeq \Sk_\II^{int}(\Sigma)$$ between the stated skein algebra and the $\II$ internal skein algebra.

    In particular, for quantum $SL_2$ at a root of unity, L\^e's stated skein algebras match Ben-Zvi--Brochier--Jordan's moduli algebras. 
\end{theorem}

We prove Theorem \ref{thm:statedinternalskein} using the following intermediary result:
\begin{proposition}\label{prop:ResFunForCcomod}
    Let $j:\AA\inj \mathcal O{-}\comod \simeq \widehat\II$ be the inclusion of $\AA$ into all comodules, and $\widetilde{j}: \widehat\AA\to\widehat\II$ its cocontinuous extension. Then $\widetilde j \simeq Res$.
\end{proposition}
\begin{proof}
    On a presheaf $F\in \widehat\AA$, the cocontinuous extension of $j$ is given by 
    $$\widetilde j (F) = \int^{V\in \AA} V \otimes F(V) \in \mathcal{O}{-}\comod$$
    which, under the equivalence $\mathcal{O}{-}\comod \simeq \Fun(\II^{op}, \Vect)$ of Example \ref{ex:C-comod}, becomes
    $$\widetilde j (F) = \left[ P\mapsto\int^{V\in \AA} \Hom(P,V) \otimes F(V)\right] \simeq \left[ P\mapsto F(P)\right]$$
by the co-Yoneda lemma, which is the restriction of $F$ to $\II$ as claimed.
\end{proof}

\begin{proof}[Proof of Theorem \ref{thm:statedinternalskein}]
Applying Theorem \ref{thm:compareIIandAAinternalskeins} and Proposition \ref{prop:ResFunForCcomod}, we obtain
    $$\Sk^{int}_\II(\Sigma) \simeq \Res(\Sk^{int}_\AA(\Sigma)) \simeq \tilde j(\Sk^{int}_\AA(\Sigma))$$
which matches Definition \ref{def:statedskeinalgebra}. 
\end{proof}

\subsection{There is no admissible stated skein algebra}
A phenomenon analogous to the disappearance of admissibility conditions in Theorem \ref{thm:statedinternalskein} was noticed by the second author in discussions with Francesco Costantino and Matthieu Faitg several years ago.

We explain it here as it might help the reader familiar with stated skein algebras get a better understanding the agreement between $\AA$ stated and $\II$ internal skein algebras.

Suppose we're in the situation $\II\subseteq\AA\subseteq \mathcal O {-}\comod^{fd}$ as above. One can naively define a notion of admissible stated skein algebra $\SS_\II^{adm}(\Sigma)$ by mimicking the definition of stated skein algebra and asking that the skeins are admissible in the usual sense, without putting any restriction on the states. In a coend description, this is 
$$\SS_\II^{adm}(\Sigma) := \int^{X\in \AA} j(A) \otimes \Sk_\II(\Sigma\times I; X,\emptyset) \in \mathcal O {-}\comod$$
By the arguments above, this is simply $\Res(\widehat\iota(\Sk_\II^{int}(\Sigma)))\simeq \Sk_\II^{int}(\Sigma)$ which we have shown agrees with the stated skein algebra, but we will now give a more concrete skein-theoretic argument.

Choose $\pi:P\to \unit$ a non-zero morphism from an object of $\II$, and $x\in \fib(P)$ mapping to $1\in \fib(\unit)=\Bbbk$. We can build a stated skein $t\in \SS_\II^{adm}(D^2)$ given by a single strand colored by $P$, meeting the boundary with state $x$ and ending by a coupon colored by $\pi$. It can be seen as an element of the stated skein algebra by the embedding $D^2\inj \Sigma$. Note that in the presence of other projective strands, or in a setting without admissibility conditions, $t$ is equivalent to the empty skein by applying a boundary skein relation, as $\pi(x) = 1$.

Given a stated skein $(s,\Gamma)$, one can add a copy of $t$ next to it, which is the same thing as product with $t$. Since $t$ is admissible, the resulting stated skein is also admissible, and this procedure provides a map
$$\SS_\AA(\Sigma) \to \SS_\II^{adm}(\Sigma)$$
which is an inverse to the canonical map in the other direction given by the inclusion of admissible stated skeins in all stated skeins.

\small
\bibliography{mybib}{}
\bibliographystyle{alpha}
\end{document}